\documentclass[10pt, UTF8]{ctexart}
\usepackage{abstract}
\ctexset{abstractname = {Abstract}}
\ctexset{bibname = References}
\ctexset{proofname = $\mathbf{Proof}$ }
\usepackage{setspace}
\usepackage{graphicx}
\usepackage{subfigure}
\usepackage{algorithm}
\usepackage{algorithmic}
\usepackage{geometry}
\usepackage{amsmath,amssymb,amsthm}
\usepackage{mathrsfs}
\numberwithin{equation}{section}
\usepackage{float}
\usepackage{hyperref}
\usepackage{xcolor}

\usepackage{marvosym}
\usepackage{authblk}
\usepackage{latexsym}
\newcommand\keywords[1]{\textbf{Keywords:}#1}
\usepackage{titlesec}

\titleformat*{\section}{\Large\bfseries\raggedright}
\usepackage{caption}

\newtheorem{remark}{Remark}[section] 
\newtheorem{definition}{Definition}[section]
\newtheorem{lemma}{Lemma}[section]
\newtheorem{corollary}{Corollary}[section]
\newtheorem{theorem}{Theorem}[section]
\newtheorem{example}{Example}[section]
\usepackage{tikz}
\usepackage{cite}
\usepackage[numbers,sort&compress]{natbib}
\numberwithin{figure}{section}
\begin{document}
	\title{Distribution Dependent Backward Stochastic Differential Equations Driven by $G$-Brownian Motion}
	\date{}
	\author[1]{Hao Jiang}
	\author[2]{Panyu Wu\thanks{Corresponding author. ORCID No. 0000-0001-9549-8291; Email: wupanyu@sdu.edu.cn}} 
	\affil[1]{School of Mathematics, Shandong University, Jinan, China}
	\affil[2]{Zhongtai Securities Institute for Financial Studies, Shandong University, Jinan, China}
	\maketitle
	\begin{abstract}
		In this paper, we consider the distribution dependent backward stochastic differential equations driven by $G$-Brownian motion which have the following form $$Y_{t}=\xi +\int_{t}^{T}  g(s,Y_{s} ,Z_{s} ,\mathbb{F}_{s} ^{Y}  )ds+ \sum_{i,j=1}^d\int_{t}^{T}  h_{ij} (s,Y_{s} ,Z_{s} ,\mathbb{F}_{s} ^{Y}  )d \langle B^i,B^j   \rangle _{s}-\sum_{i=1}^d\int_{t}^{T}Z_{s} ^i dB_{s}^i -\left ( K_{T}-K_{t}   \right ).$$ 
		We first establish the well-posedness and a comparison theorem for this type of $G$-BSDEs with Lipschitz coefficients. Subsequently, we derive a priori estimates and prove the existence and uniqueness of solutions under the integral-Lipschitz condition.
	\end{abstract}
	\section{Introduction}
	In the realm of finance, uncertainty problems, risk measures, super-hedging and asset pricing have long been crucial aspects demanding in-depth exploration. 
	To address these issues, Peng et al. \cite{Hu2009,Peng2005,Peng2007,Peng2008,Peng2019} invented a framework of time-consistent sublinear expectation, which is now widely referred to as $G$-expectation. In $G$-expectation space, Peng constructed a distinct type of Brownian motion called $G$-Brownian motion and proposed corresponding stochastic calculus of Itô type in $G$-framework. Naturally, stochastic differential equations and backward stochastic differential equations driven by $G$-Brownian motion ($G$-BSDEs) emerged. Compared to classical BSDEs, the solutions to $G$-BSDEs involve an additional non-increasing $G$-martingale $(K_t)_{t\in[0,T]}$, which is essential for handling model uncertainty.
	
	Hu et al. (2014) \cite{Hu2014a} demonstrated the existence and uniqueness theorem for nonlinear $G$-BSDEs of general form under the Lipschitz condition.
	Bai and Lin (2014) \cite{Bai} proved the existence and uniqueness theorem under integral-Lipschitz condition for a special type of $G$-BSDEs whose generators do not contain the $z$-term. Song (2019) \cite{Song2019} studied the solution of $G$-BSDEs with generators satisfying a Lipschitz condition in $z$, uniformly continuous with linear growth and a monotonicity condition in $y$, while Wang and Zhang (2021) \cite{Wang2021} focused on the existence and uniqueness of solutions to a class of $G$-BSDEs with a non-Lipschitz condition, i.e., the generators are Lipschitz continuous in $y$ and uniformly continuous in $z$. Hu et al. (2020) \cite{Hu2020} relaxed the assumptions and considered the $G$-BSDEs with time-varying Lipschitz generators, where the time-varying coefficients need to satisfy certain integrability condition. Furthermore, Zhang and Jiang (2021) \cite{Zhang} obtained a parallel result for $G$-BSDEs with a kind of non-Lipschitz coefficients. 
	Zhao (2024) \cite{Zhao} studied the $G$-BSDEs under the condition that the generator is time-varying Lipschitz continuous with respect to $y$ and time-varying uniformly continuous with respect to $z$. 
	
	On the other hand, as crucial probabilistic models characterizing nonlinear Fokker-Planck equations and mean-field games, distribution dependent SDEs have been intensively investigated. An important precursor was the work of Kac (1956) \cite{Kac} on stochastic particle systems and propagation of chaos. Distribution dependent SDEs trace back to McKean's 1966 work \cite{McKean}, which proposed McKean-Vlasov equations (also called distribution dependent SDEs). Vlasov (1968) \cite{Vlasov} introduced the notion of mean field interaction in mathematical physics. Sznitman (1991) \cite{Sznitman} first established the existence and uniqueness of solutions of McKean-Vlasov SDEs with bounded drift coefficients and constant diffusion coefficients. Furthermore, with the help of Wasserstein distance, Méléard (1996) \cite{Meleard} proved the existence and uniqueness of solutions of McKean-Vlasov SDEs under Lipschitz condition by using the fixed point theorem.
	For more about distribution dependent SDEs, see \cite{Huang,Rockner,Wang2018}.
	Since Lasry and Lions' work (2007) \cite{Lasry},  mean-field BSDEs and distribution dependent SDEs are two key aspects under in-depth study.  For mean-field BSDEs, Buckdahn et al. (2009) \cite{Buckdahn2009a} introduced a special mean-field problem in a purely stochastic approach and deduced new kinds of BSDEs which they called mean-field BSDEs. Subsequently, in \cite{Buckdahn2009b}, Buckdahn et al. (2009) established the existence and uniqueness of solutions under the Lipschitz conditions and characterized their relationship with nonlinear PDEs. Du et al. (2011) \cite{Du} established a minimal solution for mean-field BSDEs with continuous, nondecreasing and linearly growing coefficients. 
	Li et al. (2018) \cite{Li2018} considered a general form of mean-field BSDEs where the generator depends on the law of the solutions. They investigated the existence, uniqueness, and comparison theorem for solutions under Lipschitz conditions, and proved the existence of solutions for the case of continuous coefficients of linear growth.
	Jiang et al. (2025) \cite{Jiang} further studied the corresponding results  for $L^1$ solutions of general mean-field BSDEs under the weak growth assumptions.

	Lastly, Sun (2020) introduced the mean-field $G$-BSDEs and showed the existence and uniqueness of solutions under Lipschitz condition, see \cite{Sun2020} for details. Further in Sun (2021) \cite{Sun2021}, the mean-field $G$-BSDEs with uniformly continuous coefficients were considered. Sun et al. proposed the distribution dependent $G$-SDEs, which are a generalization of mean-field $G$-SDEs, derived the existence and uniqueness theorem under Lipschitz condition in (2023) \cite{Sun2023} and subsequently extended this result to non-Lipschitz coefficients settings in (2025) \cite{Sun2025}. This motivates us to study the well-posedness and the solvability of distribution dependent $G$-BSDEs. We adopt the metric in the space of sublinear functionals introduced by Sun et al. \cite{Sun2023}, which turns out to be equivalent to the 1-Wasserstein distance when reduced to a probability space. Then we establish the well-posedness of distribution dependent $G$-BSDEs. Using the fixed point method and Picard iterative sequence method, we have proved the existence and uniqueness theorems of the solutions of distribution dependent $G$-BSDEs under Lipschitz conditions and integral-Lipschitz conditions, respectively, as well as established a comparison theorem and derived estimates for the solutions.
	
	The rest of this paper is organized as follows. In Section 2, we provide some notations and results as preliminaries related to $G$-stochastic calculus and $G$-BSDEs, then recall several metric spaces of sublinear functionals. In Section 3, we demonstrate the existence and uniqueness theorem for distribution dependent $G$-BSDEs under the Lipschitz condition and derive  a comparison theorem for the solutions. In Section 4, we deduce some a priori estimates for distribution dependent $G$-BSDEs with integral-Lipschitz generators and establish the existence and uniqueness theorem of distribution dependent $G$-BSDEs under the integral-Lipschitz condition. In Section 5, we conclude
	this paper with some discussions.
	\section{Preliminaries}
	In this section, we recall some fundamental concepts and  results regarding the $G$-stochastic calculus and $G$-BSDEs. 
	
	In Sun et al. \cite{Sun2023} (see also \cite{Sun2025}), the complete metric space $(\mathcal{D},d )$ was introduced for distributions  of random vectors. Here $\mathcal{D}$ denotes the space of functionals $f$ defined on $C_{Lip}(\mathbb{R}^n)$, which satisfy monotonicity, constants preserving, sub-additivity, positive homogeneity, and the following condition:
	$$\underset{C_\varphi\le 1}{\sup } |f(\varphi )-\mathbb{F}_\mathbf{0} (\varphi) |=\underset{C_\varphi\le 1}{\sup } |f(\varphi )-\varphi(\mathbf{0} ) |<+\infty,$$
	where $\mathbb{F}_\mathbf{0} (\varphi):=\varphi(\mathbf{0})$ and $\mathbf{0}$ is the zero vector in $\mathbb{R}^n$. The metric $d$ is defined as:
	$$d(f^1,f^2)=\underset{C_\varphi\le 1}{\sup } |f^1(\varphi )-f^2(\varphi ) |, \ f^1, f^2\in\mathcal{D}.$$
	Similarly, $(\mathcal{D}^T,d^T)$ is a complete metric space, where $\mathcal{D}^T$ denotes the space of functional processes $F=(F_t)_{t\in[0,T]}$ on $[0,T]\times C_{Lip}(\mathbb{R}^n)$ satisfying that $F_t\in\mathcal{D}$ for each $t\in[0,T]$ and $$\underset{t\in[0,T]}{\sup }\underset{C_\varphi\le 1}{\sup } |F_t(\varphi )-\mathbb{F}_\mathbf{0} (\varphi) |=\underset{t\in[0,T]}{\sup }\underset{C_\varphi\le 1}{\sup } |F_t(\varphi )-\varphi(\mathbf{0}) |<+\infty, $$
	and
	$$d^T(F^1,F^2)=\underset{t\in[0,T]}{\sup }\underset{C_\varphi\le 1}{\sup } |F_t^1(\varphi )-F_t^2(\varphi )|, \ F^1, F^2\in\mathcal{D}^T.$$
	
	Let $\Omega$ be a given nonempty set, and let $\mathcal{H}$ be a linear space of real functions defined on  $\Omega$ such that if $X_1,\cdots, X_n\in\mathcal{H}$, then $\varphi(X_1,\cdots, X_n)\in\mathcal{H}$ for each $\varphi\in C_{Lip}(\mathbb{R}^n)$ . Here $C_{Lip}(\mathbb{R}^n)$ denotes
	the linear space of functions $\varphi$ satisfying the following Lipschitz condition:
	$$\left | \varphi (x)-\varphi (y) \right | \le C_\varphi\left | x-y \right |,\  \mathrm{for} \ x,y\in\mathbb{R}^n,$$
	where $C_\varphi>0$ is the minimal Lipschitz constant for the function $\varphi$. A functional $\hat{\mathbb{E} }: \mathcal{H}\to \mathbb{R}$ is
	called a sublinear expectation if it satisfies monotonicity, constants preserving, sub-additivity and
	positive homogeneity. The triple $ ( \Omega,\mathcal{H}  ,\hat{\mathbb{E} }   ) $ is called a sublinear expectation space.
	
	\begin{definition}
		Let $X = (X_1, . . . , X_n)$ be a given $n$-dimensional random vector on a sublinear expectation space $ ( \Omega,\mathcal{H}  ,\hat{\mathbb{E} }   ) $, the sublinear functional $\mathbb{F} _X$ defined by
		$$\mathbb{F} _X:C_{Lip}(\mathbb{R}^n)\ni \varphi\mapsto	\mathbb{F} _X[\varphi]:= \hat{\mathbb{E} } [\varphi(X)]\in \mathbb{R}$$
		is called the distribution of $X$ under $\hat{\mathbb{E} } $.
	\end{definition}
	Let $(X_t)_{t\ge0}$ be an $\mathbb{R} ^n$-valued stochastic process on the sublinear expectation space $( \Omega,\mathcal{H}  ,\hat{\mathbb{E} }   ) $, the functional process $(\mathbb{F} _t^X)_{t\in[0,T]}$ defined with $\mathbb{F} ^X_t[\varphi]:=\mathbb{F} _{X_t}[\varphi]$
	is called the distribution of $(X_t)
	_{t\in[0,T]}$
	under $\hat{\mathbb{E} } $. It is easy to check that $\mathbb{F} _X\in\mathcal{D} $ and $(\mathbb{F} _t^X)_{t\in[0,T]}\in\mathcal{D}^T.$ 
	
	By sub-additivity of $\hat{\mathbb{E} } $, we have
	\begin{equation}\label{Eq.2.1}
	d(\mathbb{F}_X,\mathbb{F}_Y  )=\underset{C_\varphi\le 1}{\sup }\left | \hat{\mathbb{E}} [\varphi(X)]- \hat{\mathbb{E}} [\varphi(Y)] \right |\le\underset{C_\varphi\le 1}{\sup }\hat{\mathbb{E}}\left [ \left | \varphi(X)-\varphi(Y) \right |  \right ] \le \hat{\mathbb{E}}[|X-Y|].
	\end{equation}
	Due to  equation~\eqref{Eq.2.1}, Hölder's inequality (Proposition 1.4.2 in \cite{Peng2019}) and Jensen's inequality (Proposition 2.1 in \cite{Chen}) with respect to sublinear expectation $\hat{\mathbb{E} }$, for $\alpha\ge1$, we have
	\begin{equation}\label{Eq.2.2}
	\left ( d\left ( \mathbb{F}_X, \mathbb{F}_Y \right ) \right )^\alpha  \le\hat{\mathbb{E} }\left [ \left | X-Y \right | ^\alpha \right ] .
	\end{equation}
	
	In the rest of the paper, we let $\Omega =C_0(\mathbb{R}^+, \mathbb{R}^d)$ be the space of $\mathbb{R}^d$-valued continuous functions $(\omega_t)_{t\ge0}$ with $\omega_0=\textbf{0}$, equipped with the following distance:
	$$\rho (\omega ^1,\omega ^2):=\sum_{i=1}^{\infty } 2^{-i} \left [ \left ( \underset{t\in[0,i]}{\max}  \left | \omega ^1_t-\omega ^2_t \right |  \right ) \wedge 1  \right ],\ \mathrm{for} \ \omega ^1, \omega ^2\in\Omega. $$
	For $T>0$, set $\Omega_T:=\left \{ (\omega _{t\wedge T})_{t\ge0} :\omega\in\Omega\right \} $ and let $B_t(\omega):=\omega_t$ be the  canonical process and
	$$Lip(\Omega_T):=\left \{ \varphi (B_{t_1},B_{t_2},\cdots,B_{t_n}):t_1,\cdots,t_n\in[0,T],\ \varphi\in C_{b,Lip}(\mathbb{R}^{d\times n }) ,\ n\ge 1\right \}. $$
	
	Peng \cite{Peng2019} constructed a consistent sublinear expectation space
	$(\Omega_T,Lip(\Omega_T),\hat{\mathbb{E}},
	(\hat{\mathbb{E}}_t)_{t\in[0,T]})$
	called the $G$-expectation space and such that the canonical process
	$B=(B^1,\cdots,B^d)$ is a $d$-dimensional $G$-Brownian motion.
	The monotonic and sublinear function $G:\mathbb{S}(d)\to\mathbb{R}$
	is defined by
	$$
	G(A):=\frac{1}{2}\hat{\mathbb{E}}
	\left[\langle AB_1,B_1\rangle\right],
	\qquad A\in \mathbb{S}(d),
	$$
	where $\langle\cdot,\cdot\rangle$ is the scalar product on
	$\mathbb{R}^d$ and $\mathbb{S}(d)$ denotes the collection of
	$d\times d$ symmetric matrices. 
	
	For each given $\alpha\ge1$, the completion of $Lip(\Omega_T)$
	under the norm
	$\left\|X\right\|_{L_G^\alpha(\Omega_T)}
	:=
	\left(\hat{\mathbb{E}}[|X|^\alpha]\right)^{\frac{1}{\alpha}}$
	is denoted by $L_G^\alpha(\Omega_T)$.
	Then $\hat{\mathbb{E}}$ can be extended continuously
	to $L_G^\alpha(\Omega_T)$.
	For a given partition $0=t_0<\dots<t_N=T$ of $[0,T]$, we set
	$$
	\eta_t(\omega)
	:=
	\sum_{k=0}^{N-1}
	\zeta_k(\omega)\mathbf{1}_{[t_k,t_{k+1})}(t),
	$$
	where $\zeta_k\in Lip(\Omega_{t_k})$.
	The totality of all simple processes is denoted by $M_G^0(0,T)$.
	Moreover, if $\zeta_k\in L_G^\alpha(\Omega_{t_k})$,
	then the space is denoted by $M_G^{\alpha,0}(0,T)$.
	The following spaces of stochastic processes will be used frequently
	in the sequel: for $\alpha\ge1$,
	\begin{itemize}
		\item $M_G^\alpha(0,T)$ is the completion of $M_G^0(0,T)$
		under the norm
		$\left\|\eta\right\|_{M_G^\alpha(0,T)}
		:=
		\left(
		\hat{\mathbb{E}}\left[
		\int_0^T|\eta_t|^\alpha dt
		\right]
		\right)^{\frac{1}{\alpha}}$.
		
		\item $H_G^\alpha(0,T)$ is the completion of $M_G^0(0,T)$
		under the norm
		$\left\|\eta\right\|_{H_G^\alpha(0,T)}
		:=
		\left(
		\hat{\mathbb{E}}\left[
		\left(\int_0^T|\eta_t|^2dt\right)^{\frac{\alpha}{2}}
		\right]
		\right)^{\frac{1}{\alpha}}$.
		
		\item $S_G^0(0,T)
		:=
		\left\{
		h(t,B_{t_1\wedge t},\cdots,B_{t_n\wedge t}):
		\ t_1,\dots,t_n\in[0,T],\
		h\in C_{b,Lip}(\mathbb{R}^{1+dn})
		\right\}$.
		
		\item $S_G^\alpha(0,T)$ is the completion of $S_G^0(0,T)$
		under the norm
		$\left\|\eta\right\|_{S_G^\alpha(0,T)}
		:=
		\left(
		\hat{\mathbb{E}}\left[
		\underset{t\in[0,T]}{\sup}|\eta_t|^\alpha
		\right]
		\right)^{\frac{1}{\alpha}}$.
		
		\item $\mathfrak{S}_G^\alpha(0,T)$ is the collection of
		processes $(Y,Z,K)$ such that $Y\in S_G^\alpha(0,T)$,
		$Z\in H_G^\alpha(0,T;\mathbb R^d)$ and $K$ is a
		non-increasing $G$-martingale with $K_0=0$ and
		$K_T\in L_G^\alpha(\Omega_T)$.
	\end{itemize}
	
	For each fixed $\mathbf{a}\in\mathbb{R}^d$,
	let $B_t^{\mathbf{a}}:=\langle\mathbf{a},B_t\rangle$.
	Then $(B_t^{\mathbf{a}})_{t\ge0}$ is a
	$1$-dimensional $G_{\mathbf{a}}$-Brownian motion with
	$$
	G_{\mathbf{a}}(a)
	=
	\frac{1}{2}
	\left(
	\sigma_{\mathbf{a}\mathbf{a}^{\top}}^2 a^+
	-
	\sigma_{-\mathbf{a}\mathbf{a}^{\top}}^2 a^-
	\right),
	\qquad a\in\mathbb{R},
	$$
	where 
	$$
	\sigma_{\mathbf{a}\mathbf{a}^{\top}}^2
	:=
	2G(\mathbf{a}\mathbf{a}^{\top})
	=
	\hat{\mathbb{E}}\left[
	\langle\mathbf{a},B_1\rangle^2
	\right],
	\qquad
	\sigma_{-\mathbf{a}\mathbf{a}^{\top}}^2
	:=
	-2G(-\mathbf{a}\mathbf{a}^{\top})
	=
	-\hat{\mathbb{E}}\left[
	-\langle\mathbf{a},B_1\rangle^2
	\right].
	$$
	
	The quadratic variation process of $B^{\mathbf{a}}$ is defined by
	$$
	\langle B^{\mathbf{a}}\rangle_t
	=
	(B_t^{\mathbf{a}})^2
	-
	2\int_0^t B_s^{\mathbf{a}}dB_s^{\mathbf{a}}.
	$$
	Let $\mathbf{a}$ and $\bar{\mathbf{a}}$ be two given vectors
	in $\mathbb{R}^d$.
	The mutual variation process of $B^{\mathbf{a}}$ and
	$B^{\bar{\mathbf{a}}}$ is defined by
	$$
	\langle B^{\mathbf{a}},B^{\bar{\mathbf{a}}}\rangle_t
	=
	\frac{1}{4}
	\left[
	\langle B^{\mathbf{a}+\bar{\mathbf{a}}}\rangle_t
	-
	\langle B^{\mathbf{a}-\bar{\mathbf{a}}}\rangle_t
	\right].
	$$
	
	Peng \cite{Peng2008} defined the integrals
	$\int_0^T\eta_t dB_t^{\mathbf{a}}$ and
	$\int_0^T\eta_t d\langle B^{\mathbf{a}},
	B^{\bar{\mathbf{a}}}\rangle_t$
	for $\eta\in M_G^2(0,T)$ and $\eta\in M_G^1(0,T)$,
	respectively.
	By H\"older's inequality, it is easy to see that
	$H_G^2(0,T)=M_G^2(0,T)$,
	$H_G^\alpha(0,T)\subsetneq M_G^\alpha(0,T)$
	for $1\leq\alpha<2$, and
	$M_G^\alpha(0,T)\subsetneq H_G^\alpha(0,T)$
	for $\alpha>2$.
	Following \cite{Song2011},
	the $G$-It\^o integral with respect to
	$B^{\mathbf{a}}$ can be extended to
	$H_G^\alpha(0,T)$ for $\alpha\geq1$.
	Furthermore, the corresponding Itô isometry (Proposition 2.9 in \cite{Hu2014b}, Proposition 3.4.5 in \cite{Peng2019})
	and Burkholder-Davis-Gundy inequality (Remark 2.10 in \cite{Hu2014b}) were proposed; we list them in the following two lemmas.
	\begin{lemma}
		\label{Lemma2.1}
		For each $\eta\in M_G^2(0,T)$ and $\mathbf{a}\in\mathbb{R}^d$,
		we have
		$$
	\hat{\mathbb{E}}\left[
		\int_0^T\eta_t dB_t^{\mathbf{a}}
		\right]=0,
		$$
		$$
		\hat{\mathbb{E}}\left[
		\left(\int_0^T\eta_t dB_t^{\mathbf{a}}\right)^2
		\right]
		=
		\hat{\mathbb{E}}\left[
		\int_0^T\eta_t^2d\langle B^{\mathbf{a}}\rangle_t
		\right],
		$$
		and
		$$
		\sigma_{-\mathbf{a}\mathbf{a}^{\top}}^2
		\int_0^T|\eta_t|dt
		\le
		\int_0^T|\eta_t|d\langle B^{\mathbf{a}}\rangle_t
		\le
		\sigma_{\mathbf{a}\mathbf{a}^{\top}}^2
		\int_0^T|\eta_t|dt.
		$$
	\end{lemma}
	
	\begin{lemma}
		\label{Lemma2.2}
		If $\eta\in H_G^\alpha(0,T)$ with $\alpha\ge1$
		and $p\in(0,\alpha]$, then there exist constants
		$0<c_p<C_p<+\infty$, depending only on $p$,
		such that, for each $\mathbf{a}\in\mathbb{R}^d$
		and $t\in[0,T]$,
		$$
		\sigma_{-\mathbf{a}\mathbf{a}^{\top}}^p c_p
		\hat{\mathbb{E}}_t\left[
		\left(\int_t^T|\eta_s|^2ds\right)^{\frac{p}{2}}
		\right]\le
		\hat{\mathbb{E}}_t\left[
		\underset{t\le u\le T}{\sup}
		\left|\int_t^u\eta_s dB_s^{\mathbf{a}}\right|^p
		\right]\le
		\sigma_{\mathbf{a}\mathbf{a}^{\top}}^p C_p
		\hat{\mathbb{E}}_t\left[
		\left(\int_t^T|\eta_s|^2ds\right)^{\frac{p}{2}}
		\right].
		$$
	\end{lemma}
	
	In the sequel, we assume that the function $G$ is non-degenerate,
	that is, $\underline{\sigma}^2>0$, where
	$$
	\underline{\sigma}^2
	:=\min_{|\mathbf{a}|=1}
	\sigma_{-\mathbf{a}\mathbf{a}^{\top}}^2,
	\qquad
	\overline{\sigma}^2
	:=\max_{|\mathbf{a}|=1}
	\sigma_{\mathbf{a}\mathbf{a}^{\top}}^2.
	$$
	Consequently, the following trace inequality holds
	$$
	\frac{1}{2}\underline{\sigma}^2\operatorname{tr}(A-A')
	\le G(A)-G(A')
	\le \frac{1}{2}\overline{\sigma}^2\operatorname{tr}(A-A'),
	\qquad
	A,A'\in\mathbb{S}(d),\quad A'\le A,
	$$
	where $A'\le A$ means that $A-A'$ is positive semidefinite.
	We write $B^i=B^{\mathbf{e}_i}$ for the $i$-th coordinate
	of the $G$-Brownian motion $B$, under a given orthonormal basis
	$(\mathbf{e}_1,\cdots,\mathbf{e}_d)$ of $\mathbb{R}^d$.
	For $1\le i,j\le d$, we denote
	$\langle B\rangle_t^{ij}:=\langle B^i,B^j\rangle_t$.
	Moreover, for any $\mathbb{R}^d$-valued process
	$Z=(Z^1,\ldots,Z^d)^{\top}$ for which the stochastic integrals
	below are well defined, we write
	$$
	\int_t^T Z_s\,dB_s
	:=\sum_{i=1}^d\int_t^T Z_s^i\,dB_s^i.
	$$
	
	Consider the following $G$-BSDE (we adopt the Einstein
	summation convention for repeated indices):
	\begin{equation}
	Y_{t}=\xi +\int_{t}^{T}  g(s,Y_{s} ,Z_{s} )ds+ \int_{t}^{T}  h_{ij} (s,Y_{s} ,Z_{s} )d\left \langle B  \right \rangle _{s}^{ij}-\int_{t}^{T}Z_{s}  dB_{s} -\left ( K_{T}-K_{t}   \right ) ,\ t\in[0,T],\label{Eq.2.3}
	\end{equation}
	where the generators $$g, h_{ij}:[0,T]\times\Omega_T\times\mathbb{R}\times \mathbb{R}^{ d}\to \mathbb{R}.$$  For notational simplicity, we suppress the dependence
	of the generators on $\omega$ whenever no confusion arises. The generators $g$, $h_{ij}$ and the terminal state $\xi$
	satisfy the following assumptions introduced by
	Hu et al. \cite{Hu2014a}:
	\\
	$\mathbf{(H2.1)}$\label{H2.1}  There exists some $\beta>1$  such that $\xi\in L_G^{\beta}(\Omega_T)$ and for any $(y,z)\in\mathbb{R}\times \mathbb{R}^{d}$, $g(\cdot, \cdot, y, z)$, $h_{ij}(\cdot, \cdot, y, z)\in M^{\beta}_G(0,T)$;
	\\
	$\mathbf{(H2.2)}$\label{H2.2}  There exists a constant $L>0$ such that for any $(y_1, z_1), (y_2,z_2)\in\mathbb{R}\times \mathbb{R}^{ d}$,
	$$|g(t, y_1, z_1)-g(t, y_2, z_2)|+\sum_{i,j=1}^{d}| h_{ij} (t, y_1, z_1)- h_{ij} (t, y_2,z_2)|\le L \left(  | y_1-y_2 | + | z_1-z_2  |\right).$$
	\begin{theorem}[\cite{Hu2014a}, Theorem 4.1] \label{Th2.1}
		Assume that  \hyperref[H2.1]{$\mathbf{(H2.1)}$}  and \hyperref[H2.2]{$\mathbf{(H2.2)}$} hold. Then equation~\eqref{Eq.2.3} admits a unique solution $(Y,Z,K)\in\mathfrak{S}^{\alpha}_G(0,T)$ for any $1<\alpha<\beta$. 
	\end{theorem}

	\begin{lemma}[\cite{Hu2014b}, Proposition 2.16]\label{Lemma2.3} Assume that $(\xi^l, g^l$, $h_{ij}^l)$ $(l=1, 2)$ satisfy \hyperref[H2.1]{$\mathbf{(H2.1)}$} and \hyperref[H2.2]{$\mathbf{(H2.2)}$} for some $\beta>1$. Let $(Y^l,Z^l,K^l)\in\mathfrak{S}_G ^{\alpha}(0,T)$ for some $1<\alpha<\beta$ be the solutions of equation~\eqref{Eq.2.3} corresponding to $(\xi^l, g^l$, $h_{ij}^l)$. Set $\hat{Y} _t:=Y^1_t-Y^2_t$, $\hat{Z} _t:=Z^1_t-Z^2_t$, $\hat{K} _t:=K^1_t-K^2_t$. Then there exists a constant $C:=C(\alpha, T, L )>0$ such that
		$$|\hat{Y}_t|^{\alpha } \le C\hat{\mathbb{E} } _t\left [ |\hat{\xi}|^{\alpha } +\int_{t}^{T}|\hat{f}(s)|^{\alpha }ds \right ] ,$$
		where $\hat{f} (s):=\left | g^1(s,Y_s^2,Z_s^2)- g^2(s,Y_s^2,Z_s^2)\right | +\sum_{i,j=1}^{d} \left | h_{ij}^1(s,Y_s^2,Z_s^2)- h_{ij}^2(s,Y_s^2,Z_s^2)\right |$ .
	\end{lemma}
	
	\begin{lemma}[\cite{Hu2014a}, Lemma 3.2]\label{Lemma2.4} Let $(X_t)_{t\in[0,T]}\in S^{\alpha}_G(0,T)$ for  some $\alpha>1$. Set 
		$$X_t^N:=\sum_{k=0}^{N-1} X_{t^N_k}1_{[t^N_k,t^N_{k+1})}(t),$$
		where $t^N_k:=\frac{kT}{N} $, $X_{t_k^N}\in L_G^\alpha(\Omega_{t_k^N})$, $k=1, 2,\cdots,N$. Then $\left \| X^N-X \right \| _{S^{\alpha}_G(0,T)}\to0$.		
	\end{lemma}
	
	\begin{lemma}[\cite{Hu2014a}, Lemma 3.4]\label{Lemma2.5} Let $(X_t)_{t\in[0,T]}\in S^{\alpha}_G(0,T)$ for some $\alpha>1$ and $\alpha^*=\frac{\alpha}{\alpha-1}$. Assume that $K^l$ is a non-increasing G-martingale with $K_0^l=0$ and $K_T^l\in L^{\alpha^*}_G(\Omega_T)$ for $l=1,2$, then we have 
		$$\int_{0}^{t} (X_s)^+dK_s^1+\int_{0}^{t} (X_s)^-dK_s^2$$
		is also a non-increasing G-martingale.
	\end{lemma}
	
	\begin{lemma}[\cite{Hu2014b}, Theorem 3.10]\label{Lemma2.6} Assume that $\xi\in L^1_G(\Omega_T)$, $q(\cdot)\in L^1(0,T)$ and $Y\in S^1_G(0,T)$. If $Y_t\le\hat{\mathbb{E} }_t \left [ \xi+\int_{t}^{T}q(s)Y_sds  \right ] $, then 
		$$Y_t\le e^{\int_{t}^{T} q(s)ds}\hat{\mathbb{E}}_t [\xi].$$
	\end{lemma}
	
	\begin{lemma} [\cite{Song2011}, Theorem 3.3]\label{Lemma2.7}
		For $p\ge1$, $1<q\le2$ and $X\in L^{pq}_G(\Omega_T)$, there exists a constant $C>0$ such that
		$$\hat{\mathbb{E} }  \left[ \underset{t\in[0,T]}{\sup} \hat{\mathbb{E} }_t|X|^p\right] \le C\left ( \hat{\mathbb{E} } |X|^{pq} \right )^{\frac{1}{q} }. $$
	\end{lemma}

	\section{Distribution Dependent $G$-BSDEs with Lipschitz Condition} 
	In this section, we focus on the following 1-dimensional distribution dependent $G$-BSDE, which is a generalization of the mean-field $G$-BSDE:
	\begin{equation}\label{Eq.3.1}
	Y_{t}=\xi +\int_{t}^{T}  g(s,Y_{s} ,Z_{s} ,\mathbb{F}_{s} ^{Y}  )ds+ \int_{t}^{T}  h_{ij} (s,Y_{s} ,Z_{s} ,\mathbb{F}_{s} ^{Y}  )d\left \langle B  \right \rangle _{s}^{ij}-\int_{t}^{T}Z_{s}  dB_{s} -\left ( K_{T}-K_{t}   \right ),\ t\in[0,T]  
	\end{equation}
	where $g, h_{ij}:[0,T]\times\Omega_T\times\mathbb{R}\times \mathbb{R}^d\times\mathcal{D}\to \mathbb{R}$ and $(\mathbb{F}_t ^Y)_{t\in[0,T]}$ is the distribution functional of the stochastic process $(Y_t)_{t\in[0,T]}$. 
	Throughout this section, we work under the following assumptions:
	\\
	$\mathbf{(H3.1)}$\label{H3.1} There exists some $\beta>2$ such that $\xi\in L^{\beta}_G(\Omega_T)$ and for any $(y,z,F)\in \mathbb{R} \times \mathbb{R}^{d}\times \mathcal{D}^T  $,
	$g(\cdot ,y,z,F_{\cdot}),~h_{ij} (\cdot ,y,z,F_{\cdot} )\in M_{G}^{\beta}(0,T) $;
	\\
	$\mathbf{(H3.2)}$\label{H3.2}  There exists a constant $L>0$ such that for any $( y_1,z_1,f^1)$, $( y_2,z_2,f^2)\in \mathbb{R} \times \mathbb{R}^{d}\times \mathcal{D}$,
	\begin{align*}
	\left | g(t,y_1,z_1,f^1)- g(t,y_2, z_2, f^2)\right |&+ \sum_{i,j=1}^{d} \left | h_{ij} (t,y_1,z_1,f^1)-h_{ij} (t,y_2, z_2, f^2 )\right |\\
	&\le L\left ( \left | y_1-y_2  \right | +\left | z_1-z_2 \right |+d\left ( f^1 ,f^2  \right )   \right ).
	\end{align*}	 
	
	\begin{lemma} \label{Lemma3.1}
		Assume that $X\in M_G^{\alpha,0}(0,T)$ for some $\alpha>1$, then there exists a stochastic process sequence $\{ X^N  \} _{N\ge1}\subseteq M^0_G(0,T)$, such that $\left \| X^N-X \right \| _{S_G^\alpha (0,T)}\to0$.
	\end{lemma}
	\begin{proof}
		Let $X_t:=\sum_{k=0}^{m-1} \zeta _k\mathbf{1} _{[t_k,t_{k+1})} $, where 
		$\zeta_k\in L^\alpha _G(\Omega _{t_k})$. For each $0\le k\le m-1$, we can choose a sequence $\{\zeta_k^N\}_{N\ge1}\subseteq Lip(\Omega _{t_k})$, such that  $$\hat{\mathbb{E} } \left | \zeta_k^N-\zeta_k \right | ^\alpha \to0,\ as \ N \to \infty.$$
		Consider the simple process sequence $X_t^N:=\sum_{k=0}^{m-1} \zeta^N _k\mathbf{1} _{[t_k,t_{k+1})} $. For any $t \in [0, T]$, there exists a unique index $k$ such that $t \in [t_k, t_{k+1})$, whence
		$$\underset{t\in[0,T]}{\sup } \left | X^N_t-X_t \right | ^\alpha =\underset{0\le k\le m-1}{\max } \left | \zeta^N_k-\zeta_k \right | ^\alpha.$$
		Consequently, by the subadditivity of $\hat{\mathbb{E}}$ and the finite partition of $[0,T]$, each term in the sum converges to zero as $N \to \infty$, we can obtain
		$$\left \| X^N-X \right \| ^\alpha _{S^\alpha_G(0,T) }=\hat{\mathbb{E} } \left [ \underset{t\in[0,T]}{\sup} \left | X^N_t-X_t \right | ^\alpha  \right ] \le\sum_{k=0}^{m-1} \hat{\mathbb{E}}  \left | \zeta^N_k-\zeta_k \right | ^\alpha\to0.$$
		The proof of Lemma~\ref{Lemma3.1} is completed.
	\end{proof}
	\begin{lemma}\label{Lemma3.2}
		Assume that $X\in S^\alpha_G(0,T)$ for some $\alpha>1$, then there exists a stochastic process sequence $\{ X^N  \} _{N\ge1}\subseteq M^0_G(0,T)$, such that $\left \| X^N-X \right \| _{S_G^\alpha (0,T)}\to0$ as $N\to\infty$.
	\end{lemma}
	\begin{proof} On the one hand, according to Lemma~\ref{Lemma2.4}, we can choose  $\{ X^i  \} _{i\ge1}\subseteq M^{\alpha,0}_G(0,T)$ satisfying $\left \| X^i-X \right \|_{S_G^\alpha (0,T)} \to0$, as $i\to \infty$, which implies that for each $N\ge1$, there exists an $i_N$, such that 
		$$\left \| X^{i_N}-X \right \| _{S_G^\alpha (0,T)}<\frac{1}{2N} .$$
		On the other hand, based on Lemma~\ref{Lemma3.1},	for each fixed $i_N$, there exists a $j_N$, such that
		$$\left \|X^{i_N,j_N}-X^{i_N} \right \| _{S_G^\alpha (0,T)} <\frac{1}{2N}.$$ 
		Thus, we set $X^N:=X^{i_N,j_N}\in M^0_G(0,T)$ and conclude that $$\left \|X^{i_N,j_N}-X \right \| _{S_G^\alpha (0,T)} <\frac{1}{N},$$
		which implies that $\left \| X^N-X \right \| _{S_G^\alpha (0,T)}\to0$ as $N\to\infty$. 
		The proof of Lemma~\ref{Lemma3.2} is completed.
	\end{proof}
	\begin{lemma}\label{Lemma3.3}Let $2\le\alpha<\beta$ and let $\Phi:[0,T]\times\Omega_T\times\mathbb{R}\times \mathbb{R}^d\times\mathcal{D}\to \mathbb{R}$ be a functional such that
		$\Phi (\cdot,y,z,f)\in M^{\beta}_G(0,T)$ for each $(y,z,f)\in\mathbb{R} \times \mathbb{R}^{d}\times\mathcal{D}$ and satisfies the Lipschitz condition: for any $( y_1,z_1,f^1)$, $( y_2,z_2,f^2)\in \mathbb{R} \times \mathbb{R}^{d}\times \mathcal{D}$,
		\begin{equation}\label{3.2}|\Phi(t,y_1,z_1,f^1)-\Phi(t,y_2,z_2,f^2)|\le C \left (  |y_1-y_2|+|z_1-z_2|+d(f^1,f^2) \right ).
		\end{equation}
		If $Y \in S^{\alpha}_G(0,T)$, $Z \in H^{\alpha}_G(0,T)$, then $\Phi (\cdot,Y_\cdot,Z_\cdot,\mathbb{F}^Y_\cdot)\in H^{\alpha}_G(0,T).$
	\end{lemma}
	\begin{proof}
		According to Lemma~\ref{Lemma3.2} and the definition of $H^\alpha_G(0,T)$, for $Y\in S^{\alpha}_G(0,T)$ and $Z\in H^{\alpha}_G(0,T)$, we choose $\{Y^N\}_{N\ge1}$, $\{Z^N\}_{N\ge1}\subseteq M^0_G(0,T)$ such that $\left \| Y^N-Y \right \| _{S^{\alpha}_G(0,T)}\to0$ and $\left \| Z^N-Z \right \| _{H^{\alpha}_G(0,T)} 
		\to0$ as $N\to\infty$, where $Y^N$ and $Z^N$ have the following form:
		$$Y_t^N=\sum_{k=0}^{N-1} \zeta _{k}^N\mathbf{1} _{[t_k^N,t_{k+1}^N)},\ \ Z_t^N=\sum_{k=0}^{N-1} \eta _{k}^N\mathbf{1} _{[t_k^N,t_{k+1}^N)}, $$
		where $\zeta _{k}^N, \eta _{k}^N\in Lip(\Omega _{t_k^N}).$ Then, following the Lipschitz condition \eqref{3.2} and equation~\eqref{Eq.2.2}, we have
		\begin{align*}
		&\hat{\mathbb{E} }\left [  \int_{0}^{T}  |\Phi (t,Y_t^N,Z_t^N,\mathbb{F}_t^{Y^N} )-\Phi (t,Y_t,Z_t,\mathbb{F}_t^{Y} )|^2dt\right ] ^{\frac{\alpha }{2} } \\
		\le&C\hat{\mathbb{E} }\left [  \int_{0}^{T}  \left ( |Y^N_t-Y_t|^{2}+|Z^N_t-Z_t|^{2}+d^{2}(\mathbb{F}^{Y^N}_t,\mathbb{F}_t^Y) \right )  dt\right ] ^{\frac{\alpha }{2} } \\
		\le&C\hat{\mathbb{E} } \left [ \int_{0}^{T} |Y^N_t-Y_t|^2dt \right ] ^{\frac{\alpha}{2} }+C\hat{\mathbb{E} } \left [ \int_{0}^{T} |Z^N_t-Z_t|^2dt \right ] ^{\frac{\alpha}{2} } +C \left( \int_{0}^{T} d^2(\mathbb{F}^{Y^N}_t,\mathbb{F}_t^Y)  dt \right ) ^{\frac{\alpha}{2} }\\
		\le&C\hat{\mathbb{E} } [ \underset{t\in[0,T]}{\sup}  |Y^N_t-Y_t|^{\alpha }   ]  +C\hat{\mathbb{E} } \left [ \int_{0}^{T} |Z^N_t-Z_t|^2dt \right ] ^{\frac{\alpha}{2} } +C \left( \int_{0}^{T} \hat{\mathbb{E} }|Y^N_t-Y_t|^{2 }    dt \right ) ^{\frac{\alpha}{2} }\\
		\le&C\hat{\mathbb{E} } [ \underset{t\in[0,T]}{\sup}  |Y^N_t-Y_t|^{\alpha }   ]  +C\hat{\mathbb{E} } \left [ \int_{0}^{T} |Z^N_t-Z_t|^2dt \right ] ^{\frac{\alpha}{2} } +C \left(\hat{\mathbb{E} } [ \underset{t\in[0,T]}{\sup}  |Y^N_t-Y_t|^2  ]\right)^{\frac{\alpha}{2} }\\
		\le&C\hat{\mathbb{E} } [ \underset{t\in[0,T]}{\sup}  |Y^N_t-Y_t|^{\alpha }   ]  +C\hat{\mathbb{E} } \left [ \int_{0}^{T} |Z^N_t-Z_t|^2dt \right ] ^{\frac{\alpha}{2} }\to 0, \ as \ N\to\infty.
		\end{align*}
		where the last inequality follows from Hölder's inequality for $\hat{\mathbb{E} }$. 
		
		We only need to prove that $\Phi (\cdot,Y_\cdot^N,Z_\cdot^N,\mathbb{F}_\cdot^{Y^N} )\in H^\alpha_G(0,T)$, that is, we only need to prove $\Phi(\cdot,\zeta,\eta,\mathbb{F}^\zeta )\mathbf{1} _{[s,t)}\in H_G^\alpha(0,T)$ where $\zeta$, $\eta \in Lip(\Omega_s)$.
		Due to $\zeta$, $\eta \in Lip(\Omega_s)$, there exists an $M>0$ such that $|\zeta|\le M$ and $|\eta|\le M$. For each $n\ge1$, there exists an open cover $\{G_i\}_{i\in I}$ of $\mathbb{R}^{1+d}$ with diameter $\mathrm{diam}(G_i)\le\frac{1}{n}$ for each $i\in I$. 
		By partition of unity theorem, there exists a nonnegative function family  $\{\phi_i^n\}_{i\in I}\subseteq C_0^\infty(\mathbb{R}^{1+d} )$, such that $\mathrm{supp} \phi _i^n\subseteq G_i$ and $\sum_{i\in I}\phi _i^n(y,z)=1$. Furthermore, there exists a finite sub-family of $\{\phi_i^n\}_{i\in I}$, denoted by $\{\phi_i^n\}_{1\le i\le N_n}$ such that $\sum_{i=1}^{N_n}\phi _i^n(y,z)=1$ when $y, z\in[-M, M]$. Choosing $(y_i^n, z_i^n)$ such that $\phi _i^n(y_i^n, z_i^n)>0$ and let $\Phi ^n(t,y,z,f ):=\sum_{i=1}^{N_n} \Phi(t,y_i^n, z_i^n, f )\phi _i^n(y,z)$. Due to $\Phi (\cdot,y,z,f)\in M^{\beta}_G(0,T)\subseteq H^\alpha_G(0,T)$, it is easy to check that $\Phi^n(t,\zeta,\eta,\mathbb{F}^\zeta)\mathbf{1}_{[s,t)}\in H^\alpha_G(0,T)$.
		Then we have
		\begin{align*}
		|\Phi ^n(t,\zeta,\eta,\mathbb{F}^\zeta )\mathbf{1}_{[s,t)}-\Phi (t,\zeta,\eta,\mathbb{F}^\zeta )\mathbf{1}_{[s,t)} |
		\le&\sum_{i=1}^{N_n} |\Phi (t,y_i^n,z_i^n,\mathbb{F}^\zeta)-\Phi (t,\zeta,\eta,\mathbb{F}^\zeta )|\phi _i^n(\zeta,\eta)\\
		\le&C\sum_{i=1}^{N_n}\left ( |y_i^n-\zeta|+|z_i^n-\eta| \right ) \phi _i^n(\zeta,\eta)\\
		\le&\frac{2C}{n},
		\end{align*}
		which implies that $\Phi^n(t,\zeta, \eta, \mathbb{F}^\zeta)\mathbf{1}_{[s,t)}$ converges to $\Phi (t,\zeta,\eta,\mathbb{F}^\zeta )\mathbf{1}_{[s,t)}$ in $H^\alpha_G(0,T)$. Hence, we have $\Phi (t,\zeta,\eta,\mathbb{F}^\zeta )\mathbf{1}_{[s,t)}\in H^\alpha_G(0,T)$. The proof of Lemma~\ref{Lemma3.3} is completed.
	\end{proof}
	Thus, equation~\eqref{Eq.3.1} under the assumptions \hyperref[H3.1]{$\mathbf{(H3.1)}$} and \hyperref[H3.2]{$\mathbf{(H3.2)}$} is well-defined.
	
	\begin{theorem}\label{Theorem3.1}
		Assume that \hyperref[H3.1]{$\mathbf{(H3.1)}$} and \hyperref[H3.2]{$\mathbf{(H3.2)}$} hold. Then equation~\eqref{Eq.3.1} admits a unique solution $(Y,Z,K)\in \mathfrak{S} ^{\alpha}_G(0,T)$ for  any $2\le\alpha<\beta$.
	\end{theorem}
	Before proving Theorem~\ref{Theorem3.1}, we need to show the following lemmas. We consider the mapping $U:\mathcal{D}^T \to \mathcal{D}^T $ which associates with $F$ the distribution of $Y^F$, that is $U(F):=\mathbb{F} ^{Y^F}$, where $Y^F$ satisfies the following $G$-BSDE:
	\begin{equation}\label{Eq.3.3}
	Y_{t}^{F}=\xi +\int_{t}^{T}  g(s,Y_{s}^{F} ,Z_{s}^{F} ,F_{s}  )ds+ \int_{t}^{T}  h_{ij} (s,Y_{s} ^{F},Z_{s}^{F} ,F_{s}  )d\left \langle B  \right \rangle _{s}^{ij}-\int_{t}^{T}Z_{s}^{F}  dB_{s} -\left ( K_{T}^{F}-K_{t}^{F}   \right ).
	\end{equation}
	\begin{lemma}\label{Lemma3.4}Assume that \hyperref[H3.1]{$\mathbf{(H3.1)}$} and \hyperref[H3.2]{$\mathbf{(H3.2)}$} hold. 
		Then, the mapping $U$ is well-defined. Moreover, for $1<\alpha<\beta$ and $F^{1}, F^{2} \in \mathcal{D}^T $, there exists a constant $C:=C(\alpha,T)>0$, such that
		\begin{equation}\label{3.4}d_{\left [ t,T \right ] } ^{\alpha} (U(F^{1} ),U(F^{2} ))\le C\int_{t}^{T} d_{\left [ r,T \right ] } ^{\alpha}\left ( F^{1} ,F^{2}  \right )  dr, \end{equation}
		where $d_{[t,T]}(F^1,F^2):=\underset{s\in[t,T]}{\sup }  \underset{C_\varphi\le1}{\sup } \left | F_s^1(\varphi) -F_s^2(\varphi) \right | .$
	\end{lemma}
	\begin{proof}
		For a fixed $F\in \mathcal{D}^T$, equation~\eqref{Eq.3.3} becomes a general $G$-BSDE. 
		In view of Theorem~\ref{Th2.1}, there exists a unique solution $(Y^F,Z^F,K^F)\in \mathfrak{S} ^\alpha_G(0,T)$, where $1<\alpha<\beta$. We then only need to prove that $U(F)\in\mathcal{D}^T$. In fact, it follows from the subadditivity and Hölder's inequality of $\hat{\mathbb{E} }$ that
		\begin{align*}
		d_{\left [ 0,T \right ] }(U(F),\mathbb{F}_{0}  ) &=\underset{t\in \left [ 0,T \right ] }{\sup }  \underset{C_{\varphi \le 1} }{\sup }\left | \mathbb{F}_{t }^{Y^{F}}(\varphi)-\mathbb{F}_{0 }(\varphi) \right |   \\
		&=\underset{t\in \left [ 0,T \right ] }{\sup }  \underset{C_{\varphi \le 1} }{\sup }\left |\hat{\mathbb{E} } \left [ \varphi (Y_{t}^{F} ) \right ]  -\varphi (0) \right | \\
		&\le \underset{t\in \left [ 0,T \right ] }{\sup }  \underset{C_{\varphi \le 1} }{\sup }\hat{\mathbb{E} } \left [ \left | \varphi (Y_{t}^{F} ) -\varphi (0) \right |  \right ]   \\
		&\le \underset{t\in \left [ 0,T \right ] }{\sup } \hat{\mathbb{E} } \left [ \left | Y_{t}^{F}  \right |  \right ]   \\
		&\le \left ( \hat{\mathbb{E} } \left [\underset{t\in \left [ 0,T \right ] }{\sup } \left | Y_{t}^{F}  \right | ^\alpha \right ]  \right ) ^\frac{1}{\alpha } =\left \| Y^F \right \|_{S^\alpha_G(0,T)}    < +\infty. 
		\end{align*}
		Hence, the mapping $U$ is well-defined.	
		Next, we will prove the inequality \eqref{3.4}. For $F^{1}, F^{2} \in \mathcal{D}^T $,
		\begin{align}\label{3.5}
		d_{\left [ t,T \right ] } ^{\alpha }  (U(F^{1} ),U(F^{2} ))=d_{\left [ t,T \right ] } ^{\alpha }  (\mathbb{F}^{Y^{1} }  ,\mathbb{F}^{Y^{2} } )
		&=\underset{s \in \left [ t,T \right ] }{\sup}\underset{C_{\varphi }\le 1 }{\sup}\left | \hat{\mathbb{E}}  \left [ \varphi (Y_{s}^{1} ) \right ]-\hat{\mathbb{E}}  \left [ \varphi (Y_{s}^{2} ) \right ]  \right | ^{\alpha } \notag\\
		&\le \underset{s \in \left [ t,T \right ] }{\sup}\underset{C_{\varphi }\le 1 }{\sup} \hat{\mathbb{E}}  \left [ \left | \varphi (Y_{s}^{1} ) -\varphi (Y_{s}^{2} )  \right | ^{\alpha } \right ]   \notag\\
		&\le \underset{s \in \left [ t,T \right ] }{\sup}\hat{\mathbb{E} } \left [ \left | Y_{s}^{1}-Y_{s}^{2} \right |^{\alpha }    \right ], 
		\end{align}
		with $Y^l:=Y^{F^l}$, $l=1, 2$ satisfying the following BSDE:
		\begin{equation}\label{3.6}
		Y_t^l=\xi+\int_{t}^{T}  g^l(s,Y_{s}^l ,Z_{s}^l)ds+ \int_{t}^{T} h^l_{ij} (s,Y_{s}^l ,Z_{s}^l)d\left \langle B  \right \rangle _{s}^{ij}-\int_{t}^{T}Z_{s}^l dB_{s} -\left ( K_{T}^l-K_{t}^l  \right )
		\end{equation}
		with $g^l(s,y,z):=g(s,y,z,F^l_s)$, $h^l_{ij}(s,y,z):=h_{ij}(s,y,z,F^l_s)$, $l=1, 2$. According to \hyperref[H3.1]{$\mathbf{(H3.1)}$} and \hyperref[H3.2]{$\mathbf{(H3.2)}$}, we can get that $g^l$ and $h^l_{ij}$ satisfy \hyperref[H2.1]{$\mathbf{(H2.1)}$} and \hyperref[H2.2]{$\mathbf{(H2.2)}$}. Due to Lemma~\ref{Lemma2.3}, we have the following estimate:
		\begin{align}\label{3.7}
		&|Y_s^1-Y_s^2|^{\alpha } \notag\\
		\le& C\hat{\mathbb{E} }_s\left [ \int_{s}^{T}\left(\left | g^1(r,Y^2_r,Z^2_r)-g^2(r,Y^2_r,Z^2_r) \right| ^{\alpha } 
		+\sum_{i,j=1}^{d}  \left| h_{ij}^1(r,Y^2_r,Z^2_r)-h_{ij}^2(r,Y^2_r,Z^2_r) \right | ^{\alpha }\right)dr\right ]\notag\\
		=&C\hat{\mathbb{E} }_s\left [ \int_{s}^{T} \left(\left| g(r,Y^2_r,Z^2_r,F^1_r)-g(r,Y^2_r,Z^2_r,F^2_r)\right | ^{\alpha } 
		+\sum_{i,j=1}^{d}  \left| h_{ij}(r,Y^2_r,Z^2_r,F^1_r)-h_{ij}(r,Y^2_r,Z^2_r,F^2_r) \right | ^{\alpha }\right)dr\right ]\notag\\
		\le& C\int_{s}^{T} d^{\alpha }(F^1_r,F^2_r)dr.
		\end{align}
		Combining \eqref{3.5} and \eqref{3.7}, we have
		\begin{align*}
		d_{\left [ t,T \right ] } ^{\alpha }  (U(F^{1} ),U(F^{2} ))&\le C\underset{s \in \left [ t,T \right ] }{\sup } \int_{s}^{T} d^{\alpha }\left ( F_{r} ^{1} ,F_{r} ^{2}  \right )  dr  \\
		&\le C \underset{s \in \left [ t,T \right ] }{\sup }\int_{s}^{T} d_{\left [ r,T \right ] } ^{\alpha }\left ( F^{1} ,F^{2}  \right )  dr  \\
		&\le C\int_{t}^{T} d_{\left [ r,T \right ] } ^{\alpha }\left ( F^{1} ,F^{2}  \right )  dr.  
		\end{align*}
		The proof of Lemma~\ref{Lemma3.4} is completed.
	\end{proof}
	\begin{lemma}\label{Lemma3.5}
		Assume that \hyperref[H3.1]{$\mathbf{(H3.1)}$} and \hyperref[H3.2]{$\mathbf{(H3.2)}$} hold. For any $F^0\in \mathcal{D}^T $, we construct a functional sequence $(F^n)_{n\ge1}$ with $F^n=U(F^{n-1})$,  then $( F^{n}   )_{n\ge1} $ is a Cauchy sequence in $\mathcal{D}^T$. 
	\end{lemma}
	\begin{proof}
		We define the $(Y^n,Z^n,K^n)_{n\ge1}$ by the following $G$-BSDE:
		$$Y_{t}^{n} =\xi +\int_{t}^{T} g(s,Y_{s}^{n},Z_{s}^{n},F_{s} ^{n-1} )ds+\int_{t}^{T}h_{ij} (s,Y_{s}^{n} ,Z_{s}^{n},F_{s} ^{n-1})d\left \langle B  \right \rangle _{s}^{ij}-\int_{t}^{T}Z_{s}^{n}dB_{s}-\left (K_{T}^{n}-K_{t}^{n} \right ), $$
		It is easy to check that $F^n$ is the distribution of $Y^n$. By Lemma~\ref{Lemma3.4}, we can deduce that
		\begin{align*}
		&d_{\left [ t,T \right ] }^{\alpha} (F^{2},F^{1})=d_{\left [ t,T \right ] }^{\alpha} (U(F^{1}),U(F^{0}))\le C\int_{t}^{T} d_{\left [ r,T \right ] } ^{\alpha}\left ( F^{1} ,F^{0}  \right )  dr \le C(T-t)d_{\left [ t,T \right ] } ^{\alpha}\left ( F^{1} ,F^{0}  \right ),\notag\\
		&d_{\left [ t,T \right ] }^{\alpha} (F^{3},F^{2})=d_{\left [ t,T \right ] }^{\alpha} (U(F^{2}),U(F^{1}))\le C\int_{t}^{T} d_{\left [ r,T \right ] } ^{\alpha}\left ( F^{2} ,F^{1}  \right )  dr  \le \frac{C^{2} (T-t)^{2} }{2} d_{\left [ t,T \right ] }^{\alpha} (F^{1} ,F^{0} ).
		\end{align*}
		Repeating the above procedure, for each $n\ge1$,
		\begin{equation*}d_{\left [ t,T \right ] }^{\alpha} (F^{n+1},F^{n})=d_{\left [ t,T \right ] }^{\alpha} (U(F^{n}),U(F^{n-1}))\le \frac{C^{n} (T-t)^{n} }{n!} d_{\left [ t,T \right ] }^{\alpha} (F^{1} ,F^{0} ).\end{equation*}
		For $m,n\ge1$, 
		$$d^T (F^{m},F^{n})\le \sum_{k=n}^{m-1}  d^T (F^{k+1},F^{k})  \le  \sum_{k=n}^{m-1} \left (\frac{C^{k} T^{k} }{k!} \right ) ^{\frac{1}{\alpha} }   d^T (F^{1} ,F^{0} ).$$
		Due to the convergence of $\displaystyle{\sum_{n=1}^{\infty}  \left ( \frac{C^{n} T^{n} }{n!} \right )^{\frac{1}{\alpha} }}$, $( F^{n})_{n\ge1}$ is a Cauchy sequence in $(\mathcal{D}^T,d^T)$. The proof of Lemma~\ref{Lemma3.5} is completed.
	\end{proof}
	\textbf{Proof of Theorem~\ref{Theorem3.1}:}
	Since $(\mathcal{D}^T, d^T)$ is a complete metric space, based on Lemma~\ref{Lemma3.5}, there exists a unique $F^{\ast } \in\mathcal{D}^T$, such that $\displaystyle{\lim_{n \to \infty} d^T(F^{n},F^{\ast }  )=0}$. Combined with \eqref{3.4}, we can obtain that
	\begin{align*}
	d^T (U(F^{\ast } ),F^{\ast } )&\le \lim_{n \to \infty} \left [ d^T (U(F^{\ast } ),F^{n } )+d^T (F^{n } ,F^{\ast } ) \right ] \\
	&\le\lim_{n \to \infty} \left [  d^T(U(F^{\ast  }) ,U(F^{n-1 } ) )+d^T (F^{n } ,F^{\ast } ) \right ] \\
	&\le \lim_{n \to \infty} \left [ \left ( CT \right ) ^{\frac{1}{\alpha } }  d^T (F^{\ast  } ,F^{n-1 }  )+d^T (F^{n } ,F^{\ast } ) \right ] = 0.
	\end{align*}
	Hence, $F^\ast$ is a fixed point, i.e.
	$U(F^{\ast } )=F^{\ast }=\mathbb{F}^{Y^{F^{\ast}}}$. 
	
	If $(Y^{F^\ast},Z^{F^\ast},K^{F^\ast})$ solves equation~\eqref{Eq.3.1}, then the distribution of $Y^{F^\ast}$ is the fixed point of $U: \mathcal{D}^T\to\mathcal{D}^T $ and vice versa. Namely, the existence and uniqueness of the fixed point of 
	$U: \mathcal{D}^T\to\mathcal{D}^T $ is equivalent to the existence and uniqueness of the solution of equation~\eqref{Eq.3.1}. Then $(Y^{F^\ast},Z^{F^\ast},K^{F^\ast})\in\mathfrak{S}_G ^\alpha(0,T)$ is the unique solution of equation~\eqref{Eq.3.1}. The proof of Theorem~\ref{Theorem3.1} is completed.\hfill $\square$
	\begin{remark}
		The above results still hold for $n$-dimensional distribution dependent $G$-BSDEs where $n>1$.
	\end{remark}
	\begin{example}
		Let $d=1$. Consider the distribution dependent $G$-BSDE as follows:
		$$Y_t=B_T+\int _t^T[Y_s+Z_s+\inf_{a\in\mathbb R}d(\mathbb{F}_s^Y,\mathbb{F}^a )]ds-\int _t^TZ_sdB_s-(K_T-K_t).$$
		It is straightforward to verify that $g(s,y,z,F):=y+z+\inf_{a\in\mathbb R}d(F,\mathbb{F}^a )$ satisfies \hyperref[H3.1]{$\mathbf{(H3.1)}$} and \hyperref[H3.2]{$\mathbf{(H3.2)}$}. Moreover, choosing $\varphi(x)=|x-a|$ in the definition of $d$ shows that $d(\mathbb{F}_t^B,\mathbb{F}^a)=\hat{\mathbb E}[|B_t-a|]$ for every $a\in\mathbb R$; since $B_t$ and $-B_t$ coincide in distribution under $\hat{\mathbb E}$, the convex function $a\mapsto\hat{\mathbb E}[|B_t-a|]$ is even and attains its minimum at $a=0$. Therefore
		$$
		\inf_{a\in\mathbb R}d(\mathbb{F}_t^B,\mathbb{F}^a )=\hat{\mathbb E}[|B_t|]=\bar\sigma\sqrt{\frac{2t}{\pi}}.
		$$
		By a simple calculation, the equation admits the explicit solution
		$$
		Y_t=e^{T-t}\left[
		B_t+T-t+
		\frac{2\bar\sigma}{3}\sqrt{\frac2\pi}
		(T^{3/2}-t^{3/2})\right],\qquad
		Z_t=e^{T-t},\qquad K_t=0.
		$$
	\end{example}
	
Motivated by the condition used in the comparison theorem for mean-field BSDEs \cite[Theorem 2.2]{Li2018}, we establish the following comparison theorem for distribution dependent $G$-BSDEs.
	Without loss of generality, we assume that $h_{ij}^l=h_{ji}^l$
	for all $1\le i,j\le d$ and $l=1,2$, and write
	$h^l=(h_{ij}^l)_{i,j=1}^d$.

	\begin{theorem}[Comparison Theorem]\label{Th3.2}
		Assume that $(\xi^l,g^l,h^l)$ $(l=1,2)$ satisfy
		\hyperref[H3.1]{$\mathbf{(H3.1)}$} and
		\hyperref[H3.2]{$\mathbf{(H3.2)}$}.
		Let $(Y^l,Z^l,K^l)\in\mathfrak{S}_G^\alpha(0,T)$ $(l=1,2)$,
		where $2\le\alpha<\beta$, be the solutions of the following $G$-BSDEs:
		\begin{equation}\label{3.8}
		Y_t^l
		=\xi^l
		+\int_t^T
		g^l(s,Y_s^l,Z_s^l,\mathbb{F}_s^{Y^l})ds
		+\int_t^T
		h_{ij}^l(s,Y_s^l,Z_s^l,\mathbb{F}_s^{Y^l})
		d\langle B\rangle_s^{ij}-\int_t^T Z_s^l dB_s-(K_T^l-K_t^l).
		\end{equation}
		Moreover, we suppose that at least one of the pairs $(g^l,h^l)$
		satisfies the following assumption:\\
		$\mathbf{(H3.3)}$\label{H3.3}
		There exists a constant $C\ge0$ such that, for any
		$\theta^1,\theta^2\in S_G^2(0,T)$ and
		$(s,y,z)\in[0,T]\times\mathbb{R}\times\mathbb{R}^d$,
		$$g^l(s,y,z,\mathbb{F}_s^{\theta^1})
		-g^l(s,y,z,\mathbb{F}_s^{\theta^2})
		+
		2G\left(
		h^l(s,y,z,\mathbb{F}_s^{\theta^1})
		-h^l(s,y,z,\mathbb{F}_s^{\theta^2})
		\right)\le
		C\left(
		\hat{\mathbb{E}}\left[
		\big((\theta_s^1-\theta_s^2)^+\big)^2
		\right]
		\right)^{1/2}.
		$$
		If $\xi^1\le\xi^2$ and, for any
		$(s,y,z,F)\in[0,T]\times\mathbb{R}\times\mathbb{R}^d
		\times\mathcal{D}$,
		$$
		g^1(s,y,z,F)-g^2(s,y,z,F)
		+
		2G\left(h^1(s,y,z,F)-h^2(s,y,z,F)\right)\le0,
		$$
		then $Y_t^1\le Y_t^2$ for all $t\in[0,T]$.
	\end{theorem}
	
	\begin{proof}
		First, suppose that $(g^1,h^1)$ satisfies
		\hyperref[H3.3]{$\mathbf{(H3.3)}$}.
		Set $\widetilde{Y}^0:=Y^2$.
		For each $n\ge0$, let
		$(\widetilde{Y}^{n+1},\widetilde{Z}^{n+1},
		\widetilde{K}^{n+1})$
		be the unique solution of
		$$
		\begin{aligned}
		\widetilde{Y}_t^{n+1}
		=\xi^1
		+\int_t^T
		g^1(s,\widetilde{Y}_s^{n+1},\widetilde{Z}_s^{n+1},
		\mathbb{F}_s^{\widetilde{Y}^n})ds&+\sum_{i,j=1}^d\int_t^T
		h_{ij}^1(s,\widetilde{Y}_s^{n+1},\widetilde{Z}_s^{n+1},
		\mathbb{F}_s^{\widetilde{Y}^n})d\langle B\rangle_s^{ij}\\
		-\int_t^T\widetilde{Z}_s^{n+1}dB_s
		&-(\widetilde{K}_T^{n+1}-\widetilde{K}_t^{n+1}).
		\end{aligned}
		$$
		The well-definedness follows from
		Theorem~\ref{Th2.1} and
		Lemma~\ref{Lemma3.4}.
		In particular, $\widetilde{Y}^n\in S_G^2(0,T)$ for every $n\ge0$.
		
		The equations for $\widetilde{Y}^1$ and $Y^2$ have the same
		prescribed distribution argument $\mathbb{F}^{Y^2}$.
		By the ordering of the terminal conditions, the generator inequality
		in the theorem, and the comparison theorem for $G$-BSDEs without
		distribution dependence \cite[Proposition 13]{He},
		we obtain
		$$
		\widetilde{Y}_t^1\le Y_t^2=\widetilde{Y}_t^0,
		\qquad t\in[0,T].
		$$
		Suppose that $\widetilde{Y}^n\le\widetilde{Y}^{n-1}$
		for some $n\ge1$.
		Then \hyperref[H3.3]{$\mathbf{(H3.3)}$} implies that
		$$
		g^1(s,y,z,\mathbb{F}_s^{\widetilde{Y}^n})
		-g^1(s,y,z,\mathbb{F}_s^{\widetilde{Y}^{n-1}})+
		2G\left(
		h^1(s,y,z,\mathbb{F}_s^{\widetilde{Y}^n})
		-h^1(s,y,z,\mathbb{F}_s^{\widetilde{Y}^{n-1}})
		\right)
		\le0.
		$$
		Since the equations for $\widetilde{Y}^{n+1}$ and
		$\widetilde{Y}^n$ have the same terminal condition $\xi^1$,
		another application of the comparison theorem yields
		$\widetilde{Y}^{n+1}\le\widetilde{Y}^n$.
		By induction,
		$$
		\widetilde{Y}_t^{n+1}\le\widetilde{Y}_t^n\le Y_t^2,
		\qquad n\ge0,\quad t\in[0,T].
		$$
		
		We next show that $\widetilde{Y}^n$ converges to $Y^1$
		in $S_G^2(0,T)$.
		Set
		$$
		a_n(t):=
		\hat{\mathbb{E}}\left[
		\sup_{s\in[t,T]}|\widetilde{Y}_s^n-Y_s^1|^2
		\right].
		$$
		Applying \eqref{3.7} with $\alpha=2$ to
		$\widetilde{Y}^{n+1}$ and $Y^1$, which have the same terminal
		condition, gives
		$$
		|\widetilde{Y}_s^{n+1}-Y_s^1|^2
		\le
		C\int_s^T
		d^2\left(
		\mathbb{F}_r^{\widetilde{Y}^n},\mathbb{F}_r^{Y^1}
		\right)dr,
		$$
		where $C$ is independent of $n$.
		Taking the supremum over $s\in[t,T]$ and then $G$-expectation,
		and using \eqref{Eq.2.2}, we obtain
		$$
		\begin{aligned}
		a_{n+1}(t)
		\le C\int_t^T
		d^2\left(
		\mathbb{F}_s^{\widetilde{Y}^n},\mathbb{F}_s^{Y^1}
		\right)ds\le C\int_t^T
		\hat{\mathbb{E}}\left[
		|\widetilde{Y}_s^n-Y_s^1|^2
		\right]ds\le C\int_t^T a_n(s)ds.
		\end{aligned}
		$$
		Iterating this inequality yields
		$$
		a_n(t)\le
		\frac{C^n(T-t)^n}{n!}a_0(0).
		$$
		Since
		$$
		a_0(0)=
		\|Y^2-Y^1\|_{S_G^2(0,T)}^2<\infty,
		$$
		we have $a_n(0)\to0$.
		Consequently, the inequality $\widetilde{Y}^n\le Y^2$ implies
		$$
		0\le
		\hat{\mathbb{E}}\left[
		\sup_{t\in[0,T]}
		\big((Y_t^1-Y_t^2)^+\big)^2
		\right]
		\le \lim_{n \to \infty} a_n(0)=0.
		$$
		Thus $Y_t^1\le Y_t^2$ for all $t\in[0,T]$.
		
		If $(g^2,h^2)$ satisfies
		\hyperref[H3.3]{$\mathbf{(H3.3)}$},
		we instead set $\widetilde{Y}^0:=Y^1$ and define the same
		iteration with $(\xi^2,g^2,h^2)$ in place of
		$(\xi^1,g^1,h^1)$.
		The initial comparison gives $Y^1=\widetilde{Y}^0\le\widetilde{Y}^1$.
		Applying \hyperref[H3.3]{$\mathbf{(H3.3)}$} to
		$\widetilde{Y}^{n-1}\le\widetilde{Y}^n$ and using the comparison
		theorem at each step, we obtain
		$$
		Y_t^1\le\widetilde{Y}_t^n\le\widetilde{Y}_t^{n+1},
		\qquad n\ge0,\quad t\in[0,T].
		$$
		The same estimate, now applied to $\widetilde{Y}^n-Y^2$,
		shows that
		$$
		\|\widetilde{Y}^n-Y^2\|_{S_G^2(0,T)}\to0.
		$$
		Passing to the limit yields $Y_t^1\le Y_t^2$
		for all $t\in[0,T]$.
	\end{proof}
	
	\begin{corollary}
		Assume that $(\xi^l,g^l,h^l)$ $(l=1,2)$ satisfy
		\hyperref[H3.1]{$\mathbf{(H3.1)}$} and
		\hyperref[H3.2]{$\mathbf{(H3.2)}$}.
		Let $(Y^l,Z^l,K^l)\in\mathfrak{S}_G^\alpha(0,T)$ $(l=1,2)$,
		where $2\le\alpha<\beta$, be the solutions of the $G$-BSDEs
		\eqref{3.8}.
		Moreover, we suppose that at least one of the pairs $(g^l,h^l)$
		is non-decreasing in the following sense: for any
		$\theta^1,\theta^2\in S_G^2(0,T)$ and any
		$(s,y,z)\in[0,T]\times\mathbb{R}\times\mathbb{R}^d$,
		whenever $\theta_s^1\le\theta_s^2$, we have
		\begin{equation}\label{distribution monotonicity}
		g^l(s,y,z,\mathbb{F}_s^{\theta^1})
		\le g^l(s,y,z,\mathbb{F}_s^{\theta^2}),\qquad
		h^l(s,y,z,\mathbb{F}_s^{\theta^1})
		\le h^l(s,y,z,\mathbb{F}_s^{\theta^2}).
		\end{equation}
		If $\xi^1\le\xi^2$, $g^1\le g^2$ and $h^1\le h^2$
		for
		$(s,y,z,F)\in[0,T]\times\mathbb{R}\times\mathbb{R}^d
		\times\mathcal{D}$,
		then $Y_t^1\le Y_t^2$ for all $t\in[0,T]$.
	\end{corollary}
	
	\begin{proof}
		We verify \hyperref[H3.3]{$\mathbf{(H3.3)}$}
		for the pair $(g^l,h^l)$ satisfying the stated monotonicity.
		For arbitrary $\theta^1,\theta^2\in S_G^2(0,T)$, set
		$\Theta:=\theta^1\vee\theta^2$.
		Since the maximum function is Lipschitz,
		$\Theta\in S_G^2(0,T)$.
		For fixed $(s,y,z)$, abbreviate
		$$
		J(F,F')
		:=
		g^l(s,y,z,F)-g^l(s,y,z,F')
		+2G\left(h^l(s,y,z,F)-h^l(s,y,z,F')\right).
		$$
		By the subadditivity and monotonicity of $G$, the assumed
		distribution monotonicity~\eqref{distribution monotonicity}, and
		\hyperref[H3.2]{$\mathbf{(H3.2)}$}, we have
		$$
		\begin{aligned}
		J(\mathbb{F}_s^{\theta^1},\mathbb{F}_s^{\theta^2})
		&\le
		J(\mathbb{F}_s^{\theta^1},\mathbb{F}_s^\Theta)
		+
		J(\mathbb{F}_s^\Theta,\mathbb{F}_s^{\theta^2})\le
		J(\mathbb{F}_s^\Theta,\mathbb{F}_s^{\theta^2})\\
		&\le
		C\,d(\mathbb{F}_s^\Theta,\mathbb{F}_s^{\theta^2})\le
		C\,\hat{\mathbb{E}}\left[
		(\theta_s^1-\theta_s^2)^+
		\right]\le
		C\left(
		\hat{\mathbb{E}}\left[
		\big((\theta_s^1-\theta_s^2)^+\big)^2
		\right]
		\right)^{1/2}.
		\end{aligned}
		$$
		In the third inequality we also used the Lipschitz continuity of
		$G$ on the finite-dimensional space of symmetric matrices.
		Thus \hyperref[H3.3]{$\mathbf{(H3.3)}$} holds.
		Finally, $g^1\le g^2$ and $h^1\le h^2$ imply
		$$
		g^1-g^2+2G(h^1-h^2)\le0.
		$$
		The conclusion follows from Theorem~\ref{Th3.2}.
	\end{proof}
	
	\section{Distribution Dependent $G$-BSDEs with Integral-Lipschitz Condition}
	In this section, we study the existence and uniqueness of solutions under the following integral-Lipschitz condition. 
	\\
	$\mathbf{(H4.1) }$\label{H4.1} There exist a constant $\gamma_0>0$ and a function $\gamma(\cdot):[0,T]\to\mathbb{R}_+$ satisfying $\gamma(\cdot )\in L^\beta(0,T)$ with $\beta>2$ such that for any $(y_1, z_1, f^1)$, $(y_2, z_2, f^2)\in\mathbb{R} \times \mathbb{R}^{d}\times \mathcal{D}$,
	\begin{align*}
	\left | g(t,y_1,z_1,f^1)- g(t,y_2, z_2, f^2)\right |^{2}&+ \sum_{i,j=1}^{d} \left | h_{ij} (t,y_1,z_1,f^1)-h_{ij} (t,y_2, z_2, f^2 )\right |^{2}\\
	&\le \gamma^2(t) \rho  (  \left | y_1-y_2 \right |^2 )+\gamma_0^2 \left ( \left | z_1-z_2 \right |^2+d^2(f^1,f^2)  \right ),
	\end{align*}	
	where $\rho:\mathbb{R}_+\to\mathbb{R}_+$ is a continuous, non-decreasing and concave function such that $\rho(0)=0$,
	$$\int_{0+}\frac{du}{\rho(u)}=+\infty.  $$
	\begin{remark}\label{Remark1} Since $\rho$ is a concave function, there exists a constant $A>0$, such that $\rho(u)\le A\left(1+|u|\right)$.
	\end{remark}
	\begin{lemma}[Backward Bihari's inequality, \cite{Hun}]\label{Lemma4.1} Assume that the function $u:[0,T]\to [0,+\infty) $ satisfies 
		$$u(t)\le a +\int_{t}^{T} q(s)\rho(u(s))ds, \ t\in[0,T],$$
		where $a\ge 0$ and $q:[0,T]\to [0,+\infty)$ is Lebesgue integrable, $\rho: [0,+\infty)\to[0,+\infty)$ is a continuous and non-decreasing function with $\rho(0)=0$ that satisfies $$\int_{0+}\frac{du}{\rho(u)}=+\infty.$$ Then we have 
		
		$\mathrm{(1)}$  If $a =0$, then $u(t)=0$ for all $t\in[0,T];$
		
		$\mathrm{(2)}$ If $a > 0$, for some $t_0>0$, define 
		$$v(t):=\int_{t_0}^{t}\frac{dr}{\rho(r)}, \ t>t_0  ,$$
		then, 
		$$u(t)\le v^{-1}\left ( v(a )+\int_{t}^{T} q(s)ds \right ), \ t\in[0,T],$$
		where $v^{-1}$ is the inverse function of $v$.
	\end{lemma}
	\begin{lemma}\label{Lemma4.2}Let $\beta>2$ and $\Phi:[0,T]\times\Omega_T\times\mathbb{R}\times \mathbb{R}^d\times\mathcal{D}\to \mathbb{R}$ be a functional such that
		$\Phi (\cdot,y,z,f)\in M^{\beta}_G(0,T)$ for each $(y,z,f)\in\mathbb{R} \times \mathbb{R}^{d}\times\mathcal D$ and $\Phi$ satisfies the integral-Lipschitz condition: for any $( y_1,z_1,f^1)$, $( y_2,z_2,f^2)\in \mathbb{R} \times \mathbb{R}^{d}\times \mathcal{D}$,
		\begin{equation}\label{4.1}
		|\Phi(t,y_1,z_1,f^1)-\Phi(t,y_2,z_2,f^2)|^2\le \gamma^2(t)  \rho\left(|y_1-y_2|^2\right)+\gamma_0^2|z_1-z_2|^2+\gamma_0^2d^2(f^1,f^2) .
		\end{equation}
		If $Y \in S^2_G(0,T)$, $Z \in M^2_G(0,T)$, then $\Phi (\cdot,Y_\cdot,Z_\cdot,\mathbb{F}^Y_\cdot)\in M^2_G(0,T).$
	\end{lemma}
	\begin{proof}
		For $Y\in S^2_G(0,T)$ and $Z\in M^2_G(0,T)$, we choose $\{Y^N\}_{N\ge1}$, $\{Z^N\}_{N\ge1}\subseteq M^0_G(0,T)$ such that $\left \| Y^N-Y \right \| _{S^2_G(0,T)}\to0$ and $\left \| Z^N-Z \right \| _{M^2_G(0,T)} \to0$ as $N\to\infty$. 
		Using the same argument in Lemma~\ref{Lemma3.3}, we can obtain $\Phi (\cdot , \zeta  , \eta , \mathbb{F}^\zeta   )\mathbf{1} _{[s,t)}(\cdot )\in M_G^2(0,T)$ for $\zeta ,\eta\in Lip(\Omega_s)$ by partition of unity theorem. 
		Therefore, we have $\Phi (t,Y_t^N,Z_t^N,\mathbb{F}_t^{Y^N} )\in M^2_G(0,T)$.	
	Under assumption $\eqref{4.1}$, Jensen's inequality of $\hat{\mathbb{E} }$, equation~\eqref{Eq.2.2} and the continuity of $\rho$ at 0+, we have
		\begin{align*}
		&\hat{\mathbb{E} }\left [  \int_{0}^{T}  |\Phi (t,Y_t^N,Z_t^N,\mathbb{F}_t^{Y^N} )-\Phi (t,Y_t,Z_t,\mathbb{F}_t^{Y} )|^2dt\right ] \\
		\le&\hat{\mathbb{E} }\left [  \int_{0}^{T} \left (  \gamma^2(t)\rho\left(|Y^N_t-Y_t|^{2}\right)+\gamma_0^2|Z^N_t-Z_t|^{2}+\gamma_0^2d^{2}(\mathbb{F}^{Y^N}_t,\mathbb{F}_t^Y) \right )  dt\right ] \\
		\le&\hat{\mathbb{E} } \left [ \int_{0}^{T} \gamma^2(t)\rho\left(|Y^N_t-Y_t|^{2}\right)dt \right ] +\gamma _0^2\hat{\mathbb{E} } \left [ \int_{0}^{T} |Z^N_t-Z_t|^2dt \right ]  +\gamma _0^2  \int_{0}^{T} d^2(\mathbb{F}^{Y^N}_t,\mathbb{F}_t^Y)  dt  \\
		\le&\int_{0}^{T} \gamma^2(t)\rho \left ( \hat{\mathbb{E} } | Y^N_t-Y_t |^2  \right ) dt +\gamma _0^2\hat{\mathbb{E} } \left [ \int_{0}^{T} |Z^N_t-Z_t|^2dt \right ]  +\gamma _0^2 \left( \int_{0}^{T} \hat{\mathbb{E} }|Y^N_t-Y_t|^{2 }    dt \right ) \\
		\le&\left (\int_{0}^{T}   \gamma^2(t)dt \right )\rho \left ( \left \| Y^N-Y \right \|_{S^2_G(0,T)} ^2  \right ) +\gamma _0^2\left \| Z^N-Z \right \|_{M^2_G(0,T)} ^2 +\gamma _0^2T\left \| Y^N-Y \right \|_{S^2_G(0,T)} ^2\to 0.
		\end{align*}
		It implies that $\Phi (t,Y_t^N,Z_t^N,\mathbb{F}_t^{Y^N} )$ converges to $\Phi (t,Y_t,Z_t,\mathbb{F}_t^{Y} )$ in $M^2_G(0,T)$. Therefore, we have $\Phi (t,Y_t,Z_t,\mathbb{F}_t^{Y} )\in M^2_G(0,T)$. The proof of Lemma~\ref{Lemma4.2} is completed.
	\end{proof}
	The Lemma~\ref{Lemma4.2} ensures that equation~\eqref{Eq.3.1} is well-defined under the integral-Lipschitz condition.

	For simplicity of presentation, we give the proof
	for the case $d=1$, and the case $d>1$ can be
	treated analogously. In the sequel, for convenience and without loss of generality, we let $h_{ij}=0$, which is legitimate because $d\langle B\rangle^{ij}_s$ is absolutely continuous with respect to $ds$ with bounded density (see \cite{Denis,Peng2019}), so the $h$-term can be absorbed into $g\,ds$ without changing the form of \hyperref[H4.1]{$\mathbf{(H4.1) }$}.
	In order to prove the main theorem in this section, we construct an approximate sequence using a Picard-type iteration as follows: $Y^0_t=0$, 
	\begin{equation}\label{4.2}
	Y_t^n=\xi +\int_{t}^{T}g(s,Y_s^{n-1},Z_s^n,\mathbb{F} _s^{n-1}) ds-\int_{t}^{T}Z_s^ndB_s-(K_T^n-K_t^n), \ t\in[0,T],\ n\ge1,
	\end{equation}
	where $\mathbb{F} ^n_s:=\mathbb{F} ^{Y^n}_s$. It is easy to check that $g(s,Y_s^{n-1},z,\mathbb{F}_s^{n-1} )$ satisfies assumption $\hyperref[H2.1]{\mathbf{(H2.1) }}$ and $\hyperref[H2.2]{\mathbf{(H2.2) }}$, which implies that for each $n\ge1$, the above equation has a unique solution  $(Y^n,Z^n,K^n)\in\mathfrak{S}^2 _G(0, T)$. Hence, the Picard-type sequence is well-defined. In the following analysis, we will give several lemmas in order to prove the convergence of sequence $(Y^n)_{n\ge1}$, which will be used to prove the existence of the solution for equation~\eqref{Eq.3.1} under assumption $\hyperref[H3.1]{\mathbf{(H3.1) }}$ and $\hyperref[H4.1]{\mathbf{(H4.1) }}$.

	\begin{lemma}[A Priori Estimate]\label{Lemma4.3}
		Assume that $\hyperref[H3.1]{\mathbf{(H3.1) }}$ and $\hyperref[H4.1]{\mathbf{(H4.1) }}$ hold.
		Let $\hat{Y} _t^{n,k}:=Y _t^{n+k}-Y _t^{n}, \hat{Z} _t^{n,k}:=Z_t^{n+k}-Z_t^{n}$ and $ \hat{K} _t^{n,k}:=K _t^{n+k}-K _t^{n}$, where $(Y^n,Z^n,K^n)\in\mathfrak{S}_G ^{2}(0,T)$  is the solution of equation~\eqref{4.2}. Then there exists a constant $C:=C(\gamma_0,   \underline{\sigma }, T )>0$ such that
		$$\hat{\mathbb{E} }|\hat{K} _T^{n,k}|^2+\hat{\mathbb{E} } \left [\int_{t}^{T}  | \hat{Z} ^{n,k}_s  | ^2ds \right ]\le  C\left ( \left \| \hat{Y} ^{n,k} \right \| ^2_{S^2_G(t,T)} + \rho\left(\left \| \hat{Y} ^{n-1,k} \right \| ^2_{S^2_G(t,T)}\right) +\left \| \hat{Y} ^{n-1,k} \right \| ^2_{S^2_G(t,T)}   \right). $$
	\end{lemma}
	
	\begin{proof}
		Applying $G$-Itô formula (Theorem 8.3.4 in \cite{Peng2019}) to $|\hat{Y}_t^{n,k}|^2$, we have
		$$| \hat{Y} _t^{n,k}  |^2+\int_{t}^{T} |\hat{Z} _s^{n,k}|^2d\langle B\rangle_s+\int_{t}^{T} 2\hat{Y} _s^{n,k}\hat{Z} _s^{n,k}dB_s+\int_{t}^{T}2\hat{Y} _s^{n,k}d\hat{K} _s^{n,k}=\int_{t}^{T} 2\hat{Y} _s^{n,k}\hat{g} _s^{n,k}ds,$$
		where $\hat{g} ^{n,k}_s:=g(s,Y^{n-1+k},Z^{n+k},\mathbb{F}^{n-1+k} )-g(s,Y^{n-1},Z^{n},\mathbb{F}^{n-1} )$. Next, we consider the following stochastic process $\hat{M}^{n,k}_t:=\int_{0}^{t} 2\left [\hat{Y}^{n,k} _s\hat{Z}^{n,k} _sdB_s+(\hat{Y}^{n,k} _s)^+dK^{n+k}_s+(\hat{Y}^{n,k} _s)^-dK_s^n  \right ] $, since $K^n$ and $K^{n+k}$ are non-increasing, we can get
		\begin{equation}\label{4.3}
		\int_{t}^{T} |\hat{Z} _s^{n,k}|^2d\langle B\rangle_s+\left(\hat{M}^{n,k}_T-\hat{M}^{n,k}_t\right)\le\int_{t}^{T} 2\hat{Y} _s^{n,k}\hat{g} _s^{n,k}ds.
		\end{equation}
		By assumption $\hyperref[H4.1]{\mathbf{(H4.1) }}$, Lemma~\ref{Lemma2.1}\ and equation~\eqref{Eq.2.2}, we have
		\begin{align}
		\int_{t}^{T} 2\hat{Y} _s^{n,k}\hat{g} _s^{n,k}ds
		\le&\int_{t}^{T} 2|\hat{Y} _s^{n,k}|\left ( |\gamma(s)|\rho^{\frac{1}{2} }(|\hat{Y} _s^{n-1,k}|^2)+\gamma_0|\hat{Z} _s^{n,k}| +\gamma_0d(\mathbb{F}_s^{n-1+k},\mathbb{F}_s^{n-1} )\right ) ds\notag\\
		\le&\left ( \frac{2\gamma_0^2}{\underline{\sigma}^2  } +2 \right ) \int_{t}^{T} |\hat{Y} _s^{n,k} |^2ds+\frac{1}{2} \int_{t}^{T} |\hat{Z} _s^{n,k} |^2d\langle B\rangle_s+\int_{t}^{T}  \gamma^2(s)\rho(|\hat{Y} _s^{n-1,k}|^2)ds\notag\\
		&	+ \int_{t}^{T} \gamma_0^2\ \hat{\mathbb{E} } |\hat{Y}_s ^{n-1,k}|^2ds.\label{4.4}
		\end{align}
		Combining \eqref{4.3}, \eqref{4.4} and using the non-degeneracy of $G$, we conclude that
		\begin{equation}\label{4.5}
		\int_{t}^{T} |\hat{Z} _s^{n,k} |^2ds +(\hat{M}^{n,k}_T-\hat{M}^{n,k}_t) \le C \left(\int_{t}^{T}|\hat{Y} _s^{n,k}|^2ds+\int_{t}^{T} \gamma^2(s)\rho(|\hat{Y} _s^{n-1,k}|^2) ds+\int_{t}^{T} \ \hat{\mathbb{E} } |\hat{Y}_s ^{n-1,k}|^2ds\right) .\end{equation}
		Since $\int_{0}^{t} (\hat{Y}^{n,k} _s)^+dK^{n+k}_s+\int_{0}^{t}(\hat{Y}^{n,k} _s)^-dK_s^n$ satisfies the assumptions of Lemma~\ref{Lemma2.5},
		and $\int_{0}^{t} \hat{Y}^{n,k} _s\hat{Z}^{n,k} _sdB_s$ is a symmetric $G$-martingale,  it follows that $\hat{M}^{n,k}$ is a $G$-martingale. Therefore, taking $G$-expectation $\hat{\mathbb{E} } $ on both sides of \eqref{4.5}, by sub-additivity and Jensen's inequality of $\hat{\mathbb{E} }$, we can get
		\begin{align*}
		&\hat{\mathbb{E} } \left [ \int_{t}^{T} |\hat{Z} _s^{n,k} |^2ds \right ]\\
		\le& C\hat{\mathbb{E} }\left [ \int_{t}^{T}|\hat{Y} _s^{n,k}|^2ds+\int_{t}^{T} \gamma^2(s)\rho(|\hat{Y} _s^{n-1,k}|^2) ds+\int_{t}^{T} \ \hat{\mathbb{E} } |\hat{Y}_s ^{n-1,k}|^2ds \right ]\\
		\le&C\hat{\mathbb{E} }\left [ \underset{s\in[t,T]}{\sup} |\hat{Y} _s^{n,k}|^2  \right ] +C\left ( \int_{0}^{T} \gamma ^2(s)ds \right ) \rho \left ( \hat{\mathbb{E} }\left [ \underset{s\in[t,T]}{\sup} |\hat{Y} _s^{n-1,k}|^2  \right ]  \right )+C\hat{\mathbb{E} }\left [ \underset{s\in[t,T]}{\sup} |\hat{Y} _s^{n-1,k}|^2  \right ]\\
		\le&C\left ( \left \| \hat{Y} ^{n,k} \right \| ^2_{S^2_G(t,T)} + \rho\left(\left \| \hat{Y} ^{n-1,k} \right \| ^2_{S^2_G(t,T)}\right) +\left \| \hat{Y} ^{n-1,k} \right \| ^2_{S^2_G(t,T)}   \right).
		\end{align*}
		Moreover, noting that $\left ( \hat{K} _T^{n,k}-\hat{K} _t^{n,k} \right ) =-\hat{Y} _t^{n,k}+\int_{t}^{T} \hat{g}_s ^{n,k}ds-\int_{t}^{T}\hat{Z} _s^{n,k}dB_s$. By a direct calculation, we can get
		$$\hat{\mathbb{E} }|\hat{K} _T^{n,k}|^2\le C\left ( \left \| \hat{Y} ^{n,k} \right \| ^2_{S^2_G(t,T)} + \rho\left(\left \| \hat{Y} ^{n-1,k} \right \| ^2_{S^2_G(t,T)}\right) +\left \| \hat{Y} ^{n-1,k} \right \| ^2_{S^2_G(t,T)}   \right).$$The proof of Lemma~\ref{Lemma4.3} is completed.
	\end{proof}
	\begin{lemma}\label{Lemma4.4} Assume that $\hyperref[H3.1]{\mathbf{(H3.1) }}$ and $\hyperref[H4.1]{\mathbf{(H4.1) }}$ hold. For $1<\lambda <\beta$, there exists a constant $C:=C(\gamma _0,\underline{\sigma}, T, \lambda,A   )>0$ and $T_1\in[0,T)$ such that  
		$$\hat{\mathbb{E} } \left[\underset{t\in[T_1,T]}{\sup} \underset{n\ge1}{\sup}\  |Y_t^n|^\lambda  \right]\le C,$$
		where $A$ is the constant in Remark~\ref{Remark1}.
	\end{lemma}
	\begin{proof}
		For $\epsilon>0$, we set $\tilde{Y} _t:=|Y_t^n|^2+\epsilon _\lambda$, where $\epsilon_\lambda:=\epsilon(1-\frac{\lambda}{2} )^+$. Applying $G$-Itô formula to $e^{rt}\tilde{Y} _t^\frac{\lambda}{2} $, we have
		\begin{align*}
		&e^{rt}\tilde{Y} _t^\frac{\lambda }{2}+\int_{t}^{T}re^{rs}\tilde{Y} _s^\frac{\lambda }{2} ds+\int_{t}^{T}\frac{\lambda}{2}e^{rs}\tilde{Y} _s^{\frac{\lambda }{2}-1}|Z^n_s|^2d \langle B \rangle  _s+\int_{t}^{T} \lambda e^{rs}\tilde{Y} ^{\frac{\lambda }{2}-1 }Y_s^nZ_s^ndB_s+\int_{t}^{T}\lambda e^{rs}\tilde{Y} ^{\frac{\lambda }{2}-1 }Y_s^ndK^n_s \\
		=& e^{rT}(|\xi|^2+\epsilon_\lambda)^{\frac{\lambda }{2} } +\int_{t}^{T} \lambda e^{rs}\tilde{Y} _s^{\frac{\lambda }{2} -1}Y^n_sg(s,Y_s^{n-1},Z_s^n,\mathbb{F}^{n-1}_s )ds+\lambda \left ( 1-\frac{\lambda }{2}  \right ) \int_{t}^{T} e^{rs}\tilde{Y} _s^{\frac{\lambda }{2} -2}|Y_s^n|^2|Z_s^n|^2d\langle B\rangle_s.
		\end{align*}
		On the one hand, $K^n$ is a non-increasing process, then we have $$\int_{t}^{T}\lambda e^{rs}\tilde{Y} ^{\frac{\lambda }{2}-1 }\left ( Y_s^n \right ) ^+dK^n_s\le \int_{t}^{T}\lambda e^{rs}\tilde{Y} ^{\frac{\lambda }{2}-1 }Y_s^ndK^n_s.$$ 
		Noticing that $$\lambda \left ( 1-\frac{\lambda }{2}  \right ) \int_{t}^{T} e^{rs}\tilde{Y} _s^{\frac{\lambda }{2} -2}|Y_s^n|^2|Z_s^n|^2d\langle B\rangle_s\le\lambda \left ( 1-\frac{\lambda }{2}  \right ) \int_{t}^{T} e^{rs}\tilde{Y} _s^{\frac{\lambda }{2} -1}|Z_s^n|^2d\langle B\rangle_s,$$
		where the above inequality holds for $1<\lambda<2$ because $|Y_s^n|^2\le\tilde{Y}_s$ and $1-\frac{\lambda}{2}>0$, and is in fact an equality for $\lambda\ge2$. Hence, we conclude that
		\begin{align}\label{4.6}
		&e^{rt}\tilde{Y} _t^\frac{\lambda }{2}+\int_{t}^{T}re^{rs}\tilde{Y} _s^\frac{\lambda }{2} ds+\int_{t}^{T}\frac{\lambda}{2}e^{rs}\tilde{Y} _s^{\frac{\lambda }{2}-1}|Z^n_s|^2d \langle B \rangle  _s+\left ( M^n_T-M_t^n \right )\notag\\
		\le& e^{rT}(|\xi|^2+\epsilon_\lambda)^{\frac{\lambda }{2} } +\int_{t}^{T} \lambda e^{rs}\tilde{Y} _s^{\frac{\lambda }{2} -1}|Y^n_s||g(s,Y_s^{n-1},Z_s^n,\mathbb{F}^{n-1}_s )|ds+\lambda \left ( 1-\frac{\lambda }{2}  \right ) \int_{t}^{T} e^{rs}\tilde{Y} _s^{\frac{\lambda }{2} -1}|Z_s^n|^2d\langle B\rangle_s,
		\end{align}
		where $M^n_t:=\int_{0}^{t} \lambda e^{rs}\tilde{Y} ^{\frac{\lambda }{2}-1 }Y_s^nZ_s^ndB_s+\int_{0}^{t}\lambda e^{rs}\tilde{Y} ^{\frac{\lambda }{2}-1 }(Y_s^n)^+dK^n_s.$ 
		
		Let $g_0(s):=g(s,0,0,\mathbb{F}_0)$, by assumption $\hyperref[H4.1]{\mathbf{(H4.1) }}$ and Young's inequality, we have
		\begin{align}\label{4.7}
		&\int_{t}^{T}\lambda e^{rs}\tilde{Y} _s^{\frac{\lambda }{2} -1}|Y^n_s||g(s,Y_s^{n-1},Z_s^n,\mathbb{F}^{n-1}_s )|ds\notag\\
		\le&  \int_{t}^{T} \lambda e^{rs}\tilde{Y} _s^{\frac{\lambda }{2} -1}|Y^n_s|\left (|g_0(s)|+ \gamma(s)\rho^\frac{1}{2} (|Y^{n-1}_s|^2)+\gamma_0|Z_s^n|+\gamma_0d(\mathbb{F}^{n-1}_s,\mathbb{F}_0) \right ) ds\notag\\
		\le& \int_{t}^{T} \lambda e^{rs}\tilde{Y} _s^{\frac{\lambda }{2} -1}|Y^n_s|\left (|g_0(s)|+ A^{\frac{1}{2} }  \gamma(s)(1+|Y^{n-1}_s|)+\gamma_0|Z_s^n|+\gamma_0\hat{\mathbb{E}} |Y_s^{n-1}| \right ) ds\notag\\
		\le&\left ( (2A^{\frac{\lambda }{2(\lambda -1)} } +\gamma _0^{\frac{\lambda}{\lambda -1} }+1)(\lambda-1)+ \frac{\gamma_0^2\lambda}{\underline{\sigma } ^2(\lambda -1)} \right ) \int_{t}^{T} e^{rs}\tilde{Y} _s^{\frac{\lambda }{2} } ds+\int_{t}^{T} e^{rs}(|\gamma(s)|^\lambda+|g_0(s)|^\lambda) ds\notag\\
		&	+\int_{t}^{T} e^{rs}|\gamma(s)|^\lambda|Y_s^{n-1}|^\lambda ds+\int_{t}^{T} e^{rs}\hat{\mathbb{E}} |Y_s^{n-1}|^\lambda ds+\frac{\lambda (\lambda-1)}{4} \int_{t}^{T} e^{rs}\tilde{Y} _s^{\frac{\lambda }{2} -1}|Z_s^n|^2d\langle B\rangle_s.
		\end{align}
		Setting $r=(2A^{\frac{\lambda }{2(\lambda -1)} } +\gamma _0^{\frac{\lambda }{\lambda-1} }+1)(\lambda-1)+ \frac{\gamma_0^2\lambda }{\underline{\sigma } ^2(\lambda-1)},$ combining \eqref{4.6} and \eqref{4.7}, we have
		\begin{align}\label{4.8}
		e^{rt}\tilde{Y} _t^{\frac{\lambda}{2}}+\left ( M^n_T-M_t^n \right )\le& e^{rT}(|\xi|^2+\epsilon_\lambda)^{\frac{\lambda }{2}}+\int_{t}^{T} e^{rs}|\gamma(s)|^\lambda|Y_s^{n-1}|^\lambda ds+\int_{t}^{T} e^{rs}|g_0(s)|^\lambda ds\notag\\
		&+\int_{t}^{T} e^{rs}	|\gamma(s)|^\lambda ds+\int_{t}^{T} e^{rs}\hat{\mathbb{E}} |Y_s^{n-1}|^\lambda ds.
		\end{align}
		Since $\int_{0}^{t}\lambda e^{rs}\tilde{Y} ^{\frac{\lambda }{2}-1 }(Y_s^n)^+dK^n_s$ satisfies the assumptions of Lemma~\ref{Lemma2.5}, we conclude that it is a $G$-martingale. Furthermore, given that
		$\int_{0}^{t}\lambda e^{rs}\tilde{Y} ^{\frac{\lambda }{2}-1 }Y_s^nZ_s^ndB_s$ is a symmetric $G$-martingale, then it follows that $M^n$ is a $G$-martingale. By taking the conditional $G$-expectation $\hat{\mathbb{E}}_t$ on both sides of \eqref{4.8}, followed by taking the supremum over $n\ge1$ and letting $\epsilon\to0$, 
		it follows that
		$$\underset{n\ge1}{\sup}|Y_t^n|^\lambda\le  C\hat{\mathbb{E }}_t \left [ |\xi|^\lambda+\int_{t}^{T}|\gamma(s)|^\lambda\underset{n\ge1}{\sup} |Y_s^n|^\lambda ds+\int_{t}^{T}|g_0(s)|^\lambda ds+\int_{t}^{T}|\gamma(s)|^\lambda ds+\int_{t}^{T}\hat{\mathbb{E}} \left[\underset{n\ge1}{\sup}|Y_s^{n}|^\lambda\right] ds \right ] . $$
		Based on Lemma~\ref{Lemma2.6}, we can get
		$$\underset{n\ge1}{\sup}\left|Y^n_t\right|^\lambda\le Ce^{C\int_{t}^{T}|\gamma(s)|^\lambda ds}\hat{\mathbb{E }}_t \left [ |\xi|^\lambda+\int_{t}^{T}|g_0(s)|^\lambda ds+\int_{t}^{T}|\gamma(s)|^\lambda ds+\int_{t}^{T}\hat{\mathbb{E}} \left[\underset{n\ge1}{\sup}|Y_s^{n}|^\lambda\right] ds \right ].$$
		Choosing a suitable constant $T_1$  such that $C(T-T_1)e^{C\int_{T_1}^{T}|\gamma(s)|^\lambda ds} \le \frac{1}{2}$, we have for $t\in[T_1,T]$,
		$$\underset{n\ge1}{\sup}\left|Y^n_t\right|^\lambda\le Ce^{C\int_{0}^{T}|\gamma(s)|^\lambda ds}\hat{\mathbb{E }}_t \left [ |\xi|^\lambda+\int_{0}^{T}|g_0(s)|^\lambda ds+\int_{0}^{T}|\gamma(s)|^\lambda ds\right ]+\frac{1}{2} \hat{\mathbb{E}} \left [ \underset{t\in[T_1,T]}{\sup}\underset{n\ge1}{\sup} \left|Y^n_t\right|^\lambda \right  ].$$
		Since the bound for general $1<\lambda<\beta$ follows from the case $\lambda\ge\beta/2$ by H\"older's inequality, we may assume $\beta/\lambda\le2$; then, according to Lemma~\ref{Lemma2.7} (applied with $p=1$ and $1<q=\beta/\lambda\le2$), $\hyperref[H3.1]{\mathbf{(H3.1) }}$ and $\hyperref[H4.1]{\mathbf{(H4.1) }}$ we can obtain
		\begin{align*}
		&\hat{\mathbb{E}} \left [ \underset{t\in[T_1,T]}{\sup}\underset{n\ge1}{\sup} \left|Y^n_t\right|^\lambda \right  ]\\
		\le& 2Ce^{C\left( \int_{0}^{T}|\gamma(s)|^\beta ds\right ) ^\frac{\lambda }{\beta }}\left[ \left(\hat{\mathbb{E} } |\xi|^\beta\right ) ^\frac{\lambda }{\beta }+\left(\hat{\mathbb{E} } \int_{0}^{T}|g_0(s)|^\beta ds\right ) ^\frac{\lambda }{\beta }+\left(\int_{0}^{T}|\gamma(s)|^\beta ds\right ) ^\frac{\lambda }{\beta }\right ]<+\infty.
		\end{align*}
		The proof of Lemma~\ref{Lemma4.4} is completed.
	\end{proof}

	\begin{theorem}\label{Theorem4.1}
		Assume that $\hyperref[H3.1]{\mathbf{(H3.1) }}$ and $\hyperref[H4.1]{\mathbf{(H4.1) }}$ hold. Then equation~\eqref{Eq.3.1} admits a unique solution $(Y,Z,K)\in\mathfrak{S}^2 _G(0, T)$.
	\end{theorem}
	
	\begin{proof}
		\textbf{We first prove the existence.} Applying $G$-Itô formula to $e^{rt}|\hat{Y} _t^{n,k}|^2$, we have  
		\begin{equation}\label{4.9}
		e^{rt}|\hat{Y} _t^{n,k}|^2+\int_{t}^{T} re^{rs}|\hat{Y} _s^{n,k}|^2ds+\int_{t}^{T} e^{rs}|\hat{Z} _s^{n,k}|^2d\langle B\rangle_s+(\hat{M}^{n,k}_T-\hat{M}^{n,k}_t)\le\int_{t}^{T} 2e^{rs}\hat{Y} _s^{n,k}\hat{g} _s^{n,k}ds,
		\end{equation}
		where $\hat{M}^{n,k}_t:=\int_{0}^{t} 2e^{rs}\left [\hat{Y}^{n,k} _s\hat{Z}^{n,k} _sdB_s+(\hat{Y}^{n,k} _s)^+dK^{n+k}_s+(\hat{Y}^{n,k} _s)^-dK_s^n  \right ]$ is a $G$-martingale.
		By assumption $\hyperref[H4.1]{\mathbf{(H4.1) }}$, Young's inequality and Lemma~\ref{Lemma2.1}, we have
		\begin{align}
		&\int_{t}^{T} 2e^{rs}\hat{Y} _s^{n,k}\hat{g} _s^{n,k}ds\notag\\
		\le&\int_{t}^{T} 2e^{rs}|\hat{Y} _s^{n,k}|\left ( \gamma(s)\rho^{\frac{1}{2} }(|\hat{Y} _s^{n-1,k}|^2)+\gamma_0|\hat{Z} _s^{n,k}| +\gamma_0d(\mathbb{F}_s^{n-1+k},\mathbb{F}_s^{n-1} )\right ) ds \label{4.10}\\
		\le&\left ( \frac{2\gamma_0^2}{\underline{\sigma}^2  } +2 \right ) \int_{t}^{T} e^{rs}|\hat{Y} _s^{n,k} |^2ds+\frac{1}{2} \int_{t}^{T} e^{rs}|\hat{Z} _s^{n,k} |^2d\langle B\rangle_s+\int_{t}^{T}  e^{rs}\gamma^2(s)\rho(|\hat{Y} _s^{n-1,k}|^2)ds\notag\\
		&+ \int_{t}^{T} e^{rs}\gamma_0^2\ \hat{\mathbb{E} } |\hat{Y} _s^{n-1,k}|^2 ds.\label{4.11}
		\end{align}
		Setting $r=\frac{2\gamma_0^2}{\underline{\sigma}^2  } +2$, by  \eqref{4.9} and \eqref{4.11}, we have 
		$$e^{rt}|\hat{Y} _t^{n,k}|^2+(\hat{M}^{n,k}_T-\hat{M}^{n,k}_t)\le\int_{t}^{T} e^{rs}\gamma^2(s)\rho(|\hat{Y} _s^{n-1,k}|^2) ds+\int_{t}^{T} e^{rs}\gamma_0^2\ \hat{\mathbb{E} } |\hat{Y} _s^{n-1,k}|^2ds.$$
		Taking the $G$-conditional expectation $\hat{\mathbb{E} }_t$ on both sides of the above inequality gives
		$$|\hat{Y} _t^{n,k}|^2\le C\hat{\mathbb{E} }_t\left[\int_{t}^{T} \gamma^2(s)\rho(|\hat{Y} _s^{n-1,k}|^2)ds+\int_{t}^{T}  \hat{\mathbb{E} }|\hat{Y} _s^{n-1,k} |^2  ds\right],$$
		Furthermore, taking $\hat{\mathbb{E} }$ and the supremum on both sides of above inequality, by Jensen's inequality for $\hat{\mathbb{E} }$ and the monotonicity of $\rho$, we have 
		$$u_{n,k}(t) \le C\int_{t}^{T}\gamma^2(s)\rho\left ( u_{n-1,k}(s)   \right )ds+C\int_{t}^{T}   u_{n-1,k}(s)   ds,$$
		where $u_{n,k}(t):=\underset{s\in[t,T] }{\sup}\hat{\mathbb{E} }|\hat{Y} _s^{n,k} |^2$. Setting $v_n(t):=\underset{k\in\mathbb{N} }{\sup } \ u_{n,k}(t) $, we have
		$$v_n(t) \le C\int_{t}^{T}\gamma^2(s)\rho\left ( v_{n-1}(s)   \right )ds+C\int_{t}^{T}  v_{n-1}(s)   ds.$$
		Due to Lemma~\ref{Lemma4.4}, we have
		$$v_n(t)=\underset{k\in\mathbb{\mathbb{N} } }{\sup}\ u_{n,k}(t)\le C\underset{k\in\mathbb{\mathbb{N} } }{\sup}\ \hat{\mathbb{E}}\left [\underset{s\in[t,T]}{\sup}|Y_s^{n+k}|^2 \right ] +C\underset{k\in\mathbb{\mathbb{N} } }{\sup}\ \hat{\mathbb{E}}\left [ \underset{s\in[t,T]}{\sup}|Y_s^{n}|^2 \right ] \le2C,$$ 
		Defining $p(t):=\overline{\lim} _{n \to \infty} v_n(t)$, then $0\le p(t)\le2C$. Thus, applying the Fatou-Lebesgue theorem, for $T_1\le{t}'\le t<T$, we have
		$$	p(t) \le C\int_{t}^{T}\gamma^2(s)\rho\left ( p(s)   \right )ds+C\int_{t}^{T}  p(s)   ds\le C\int_{{t}' }^{T}\gamma^2(s)\rho\left ( p(s)   \right )ds+C\int_{t}^{T} p(s)ds.$$
		By Gronwall's inequality, we can deduce that
		$$p(t) \le Ce^{C(T-t)}\int_{{t}' }^{T}\gamma^2(s)\rho\left ( p(s)   \right )ds. $$
		Let ${t}'=t$, by backward Bihari's inequality in Lemma~\ref{Lemma4.1},  we  conclude that $p(t)=0$, which implies that 
		\begin{equation}\label{4.12}
		\displaystyle{\lim_{n \to \infty} \underset{k\in\mathbb{N}}{\sup}\underset{t\in[T_1,T]}{\sup} \hat{\mathbb{E} }|\hat{Y} _t^{n,k}|^2=0 }.
		\end{equation}
		
		Subsequently, applying $G$-Itô formula to $e^{rt}|\hat{Y} _t^{n,k}|^2$ and repeating the above steps, setting $r=\frac{2\gamma _0^2}{\underline{\sigma}^2}$ in  \eqref{4.9} and \eqref{4.10}, it follows directly that
		$$|\hat{Y}_t^{n,k}|^2\le C\hat{\mathbb{E}} _t\left [ \int_{t}^{T}|\hat{Y}_s^{n,k}|\left ( \gamma(s)\rho^{\frac{1}{2} } (|\hat{Y}_s^{n-1,k}|^2)+d(\mathbb{F}_s^{n-1+k},\mathbb{F}_s^{n-1} ) \right )  ds \right ]. $$
		Using Lemma~\ref{Lemma2.7} for $1<\lambda<\frac{2\beta}{2+\beta} $, we obtain
		\begin{align}\label{4.13}
		&\hat{\mathbb{E}} \left [  \underset{t\in[T_1,T]}{\sup}  |\hat{Y}_t^{n,k}|^2 \right ]\notag\\
		\le& C\hat{\mathbb{E}} \left \{  \underset{t\in[T_1,T]}{\sup}  \hat{\mathbb{E}} _t\left [ \int_{T_1}^{T}|\hat{Y}_s^{n,k}|\left ( \gamma(s)\rho^{\frac{1}{2} } (|\hat{Y}_s^{n-1,k}|^2)+d(\mathbb{F}_s^{n-1+k},\mathbb{F}_s^{n-1} ) \right )  ds \right ] \right \}\notag\\
		\le& C\left [ \hat{\mathbb{E}}\left (  \int_{T_1}^{T}\gamma(s)|\hat{Y}_s^{n,k}| \rho^{\frac{1}{2} } (|\hat{Y}_s^{n-1,k}|^2)ds\right)^\lambda \right ] ^{\frac{1}{\lambda } }  +C\left [ \hat{\mathbb{E}}\left (  \int_{T_1}^{T}|\hat{Y}_s^{n,k}| \ \hat{\mathbb{E}}|\hat{Y}_s^{n-1,k}|ds\right)^\lambda \right ]^{\frac{1}{\lambda } }.  
		\end{align}
		On the one hand, it follows from Hölder's inequality of $\hat{\mathbb{E}}$  that
		\begin{align}\label{4.14}
		&\hat{\mathbb{E}}\left (  \int_{T_1}^{T}\gamma(s)|\hat{Y}_s^{n,k}| \rho^{\frac{1}{2} } (|\hat{Y}_s^{n-1,k}|^2)ds\right)^\lambda\notag\\
		\le&\hat{\mathbb{E}}\left [ \left (  \int_{T_1}^{T}\gamma^2(s) \rho (|\hat{Y}_s^{n-1,k}|^2)ds\right)^\frac{\lambda}{2}\left (  \int_{T_1}^{T}|\hat{Y}_s^{n,k}|^2ds\right)^\frac{\lambda}{2}  \right ] \notag\\
		\le&\left [\hat{\mathbb{E}} \left (  \int_{T_1}^{T}\gamma^2(s) \rho (|\hat{Y}_s^{n-1,k}|^2)ds\right)^{\frac{\lambda }{2-\lambda} } \right ]^\frac{2-\lambda}{2} \left [\hat{\mathbb{E}} \left (  \int_{T_1}^{T}|\hat{Y}_s^{n,k}|^2ds\right) \right ] ^\frac{\lambda}{2}\notag\\
		\le& \left [\hat{\mathbb{E}} \left (  \int_{T_1}^{T}\gamma^2(s) \rho (|\hat{Y}_s^{n-1,k}|^2)ds\right)^{\frac{\lambda }{2-\lambda} } \right ]^\frac{2-\lambda}{2}  \left (  \int_{T_1}^{T}\hat{\mathbb{E}}|\hat{Y}_s^{n,k}|^2ds\right)  ^\frac{\lambda}{2}\notag\\
		\le& C\left [\hat{\mathbb{E}} \left (  \int_{T_1}^{T}\gamma^2(s) \rho (|\hat{Y}_s^{n-1,k}|^2)ds\right)^{\frac{\lambda }{2-\lambda} } \right ]^\frac{2-\lambda}{2}\left (\underset{k\in \mathbb{N} }{\sup }\underset{s\in[T_1,T]}\sup \hat{\mathbb{E}} |\hat{Y}_s^{n,k}|^2   \right ) ^{\frac{\lambda }{2} } .
		\end{align}
		Due to $2<\frac{2\lambda}{2-\lambda}<\beta $, according to Remark~\ref{Remark1}  and Lemma~\ref{Lemma4.4}, we have
		\begin{align}\label{4.15}
		&\hat{\mathbb{E}} \left (  \int_{T_1}^{T}\gamma^2(s) \rho (|\hat{Y}_s^{n-1,k}|^2)ds\right)^{\frac{\lambda}{2-\lambda} }\notag\\
		\le	& \hat{\mathbb{E}} \left (  \int_{T_1}^{T}A\gamma^2(s) \left ( 1+|\hat{Y}_s^{n-1,k}|^2\right )ds \right)^{\frac{\lambda }{2-\lambda} }\notag\\
		\le& C \hat{\mathbb{E}} \left (  \int_{T_1}^{T}\gamma^2(s) \left ( 1+|Y_s^{n-1+k}|^2 +|Y_s^{n-1}|^2\right )ds \right)^{\frac{\lambda }{2-\lambda} }\notag\\
		\le& C\left ( \int_{T_1}^{T} \gamma ^2(s)ds \right ) ^{\frac{\lambda }{2-\lambda} } \hat{\mathbb{E}}\left ( 1+2\underset{n\in \mathbb{N} }{\sup }\underset{s\in[T_1,T]}\sup |Y_s^{n}|^{\frac{2\lambda }{2-\lambda} } \right )<+\infty.
		\end{align}
		In view of \eqref{4.12}, \eqref{4.14} and \eqref{4.15}, we conclude that
		\begin{equation}\label{4.16}
		\hat{\mathbb{E}}\left (  \int_{T_1}^{T}\gamma(s)|\hat{Y}_s^{n,k}| \rho^{\frac{1}{2} } (|\hat{Y}_s^{n-1,k}|^2)ds\right)^\lambda\to0
		\end{equation}
		On the other hand, it follows from Hölder's inequality of $\hat{\mathbb{E}}$, Lemma~\ref{Lemma4.4} and \eqref{4.12} that
		\begin{align}\label{4.17}
		&\hat{\mathbb{E}}\left (  \int_{T_1}^{T}|\hat{Y}_s^{n,k}| \left(\hat{\mathbb{E}}|\hat{Y}_s^{n-1,k}|\right)ds\right)^\lambda\notag\\
		\le&\hat{\mathbb{E}}\left [ \left (  \int_{T_1}^{T}|\hat{Y}_s^{n,k}|^2ds\right)^\frac{\lambda}{2}\left (\int_{T_1}^{T}\left(\hat{\mathbb{E}}|\hat{Y}_s^{n-1,k}|\right)^2ds\right)^\frac{\lambda}{2}  \right ] \notag\\
		\le& C\hat{\mathbb{E} } \left [
		\underset{s\in[T_1,T]}{\sup } |\hat{Y} ^{n,k}_s|^\lambda  \right ]  \left ( \int_{T_1}^{T} \ \hat{\mathbb{E}}|\hat{Y}_s^{n-1,k}|^2ds  \right ) ^{\frac{\lambda }{2} }\notag\\
		\le& C\hat{\mathbb{E} } \left [ \underset{s\in[T_1,T]}{\sup } |Y ^{n+k}_s|^\lambda +\underset{s\in[T_1,T]}{\sup } |Y ^{n}_s|^\lambda \right ]  \left ( \underset{s\in[T_1,T]}{\sup }  \ \hat{\mathbb{E}}|\hat{Y}_s^{n-1,k}|^2  \right ) ^{\frac{\lambda }{2} }  \notag\\
		\le& C\hat{\mathbb{E} } \left [ \underset{n\in\mathbb{N} }{\sup }\underset{s\in[T_1,T]}{\sup } |Y ^{n}_s|^\lambda  \right ]\left ( \underset{k\in\mathbb{N} }{\sup } \underset{s\in[T_1,T]}{\sup }  \ \hat{\mathbb{E}}|\hat{Y}_s^{n-1,k}|^2  \right ) ^{\frac{\lambda }{2} }\to0.
		\end{align}
		Hence, by \eqref{4.16} and \eqref{4.17},  we conclude that $\left ( Y^n \right )_{n\ge1} $ is a Cauchy sequence in $S^2_G(T_1,T)$. Following the a priori estimate in Lemma~\ref{Lemma4.3},
		$(Z^n)_{n\ge 1}$ and $(K^n)_{n\ge 1}$ are Cauchy sequences in $M^2_G(T_1,T)$ and $L^2_G(\Omega_T)$ respectively.
		Then, we denote $(Y,Z,K)$ as the limits of $(Y^n,Z^n,K^n)_{n\ge1}$ in $\mathfrak{S}^2 _G(T_1, T)$. It is obvious that  $K$ is  non-increasing with $K_0=0$. For $0<s<t$, we have
		\begin{align*}
		\hat{\mathbb{E} } |\hat{\mathbb{E}}_s[K_t]-K_s |&\le\hat{\mathbb{E} }|\hat{\mathbb{E}}_s[K_t]-\hat{\mathbb{E}}_s[K^n_t]+\hat{\mathbb{E}}_s[K^n_t]-K_s|\\
		&\le\hat{\mathbb{E} }[\hat{\mathbb{E}}_s|K_t-K^n_t|]+\hat{\mathbb{E}}|\hat{\mathbb{E}}_s[K^n_t]-K_s|\\
		&\le\hat{\mathbb{E}}|K_t-K^n_t|+\hat{\mathbb{E}}|K^n_s-K_s|\\
		&\le(\hat{\mathbb{E}}|K_t-K^n_t|^2)^\frac{1}{2 } +(\hat{\mathbb{E}}|K^n_s-K_s|^2)^\frac{1}{2 }\to 0.
		\end{align*}
		Thus, $K$ is a $G$-martingale.
		
		Finally, we will prove that  the triplet $(Y,Z,K)$ is the solution of equation~\eqref{Eq.3.1} on $[T_1, T]$. This result will be proved if we can show that $\int_{T_1}^{T}g(s,Y^{n-1}_s,Z^n_s,\mathbb{F}_s^{n-1} )ds$ converges to $\int_{T_1}^{T}g(s,Y_s,Z_s,\mathbb{F}_s)ds$ in $L^2_G(\Omega_T)$ as $n\to\infty$. In fact, by continuity of $\rho$ and $\rho(0+)=0$, we have
		\begin{align*}
		&\hat{\mathbb{E} } \left [\left | \int_{T_1}^{T}g(s,Y^{n-1}_s,Z^n_s,\mathbb{F}_s^{n-1} )ds-\int_{T_1}^{T}g(s,Y_s,Z_s,\mathbb{F}_s )ds \right |  ^2  \right ] \\
		\le& C\hat{\mathbb{E} } \left [  \int_{T_1}^{T}\left | g(s,Y^{n-1}_s,Z^n_s,\mathbb{F}_s^{n-1} )-g(s,Y_s,Z_s,\mathbb{F}_s ) \right |  ^2 ds \right ]\\
		\le& C\hat{\mathbb{E} }\left [ \int_{T_1}^{T} \gamma^2(s)\rho \left ( |Y_s^{n-1}-Y_s|^2 \right ) ds \right ] +C\hat{\mathbb{E} }\left [ \int_{T_1}^{T}   |Z_s^{n}-Z_s|^2  ds \right ] +C\hat{\mathbb{E} }\left [ \int_{T_1}^{T}   d^2(\mathbb{F}^{n-1}_s,\mathbb{F} _s )  ds \right ]\\
		\le& C \left(\int_{T_1}^{T}\gamma^2(s)ds\right)\rho \left (\hat{\mathbb{E} } \underset{s\in[T_1,T]}\sup |Y_s^{n-1}-Y_s|^2 \right )   +C\hat{\mathbb{E} }\left [ \int_{T_1}^{T}   |Z_s^{n}-Z_s|^2  ds \right ] +C \int_{T_1}^{T}   \hat{\mathbb{E} } |Y_s^{n-1}-Y_s|^2  ds \to0.
		\end{align*}
		Then, taking limit in $S^2_G(T_1,T)$ on both sides of equation~\eqref{4.2}, we get the existence part of equation~\eqref{Eq.3.1}  on $[T_1,T]$. Since $T_1$ does not depend on the terminal value $\xi$, one can deduce by iteration the existence on $[T-(l+1)(T-T_1),T-l(T-T_1)]$ for each $l$ and the existence on the whole $[0,T]$. The existence has been proved.
		
		\textbf{Now we start to prove the uniqueness.}
		Assume that $(Y^1,Z^1,K^1)$ and $(Y^2,Z^2,K^2)$ are both solutions of equation~\eqref{Eq.3.1}  in $\mathfrak{S}^2 _G(0, T)$.
		\begin{align*}
		\hat{\mathbb{E}}\left | Y^1_t-Y^2_t \right | ^2&\le C\int_{t}^{T} \gamma^2(s)\rho \left ( \hat{\mathbb{E}}\left | Y^1_s-Y^2_s \right | ^2   \right ) ds+C\int_{t}^{T} \ \hat{\mathbb{E}}\left | Y^1_s-Y^2_s \right | ^2ds\\
		&\le C\int_{{t}'}^{T} \gamma^2(s)\rho \left ( \hat{\mathbb{E}}\left | Y^1_s-Y^2_s \right | ^2   \right ) ds+C\int_{t}^{T} \ \hat{\mathbb{E}}\left | Y^1_s-Y^2_s \right | ^2ds.
		\end{align*}
		By Gronwall's inequality, we have
		
		$$\hat{\mathbb{E}}\left | Y^1_t-Y^2_t \right | ^2\le Ce^{C(T-t)}\int_{{t}'}^{T} \gamma^2(s)\rho \left ( \hat{\mathbb{E}}\left | Y^1_s-Y^2_s \right | ^2   \right ) ds$$
		Let ${t}'=t$, by backward Bihari's inequality in Lemma~\ref{Lemma4.1}, we have $\hat{\mathbb{E} } \left [ \left |Y^1_t-Y^2_t   \right |^2 \right ] =0$.
		Following a similar approach, we have 
		$$\hat{\mathbb{E} } \left [ \underset{t\in[T_1,T]}{\sup}  \left |Y^1_t-Y^2_t   \right |^2 \right ] =0,$$ which implies that $Y^1=Y^2$ in $S^2_G(T_1,T)$. Moreover, using the a priori estimate in Lemma~\ref{Lemma4.3}, one can immediately deduce that $Z^1=Z^2$ and $K^1=K^2$ in $M^2_G(T_1,T)$ and $L^2_G(\Omega_T)$ respectively. 
		Then we use the same argument to prove that the uniqueness of the solution also holds on $[T-(l+1)(T-T_1),T-l(T-T_1)]$ for $l=1, 2,\cdots $. Therefore we get the uniqueness result and the proof of Theorem~\ref{Theorem4.1} is completed.
	\end{proof}
	\begin{remark}
		The above results still hold for $n$-dimensional distribution dependent $G$-BSDEs where $n>1$.
	\end{remark}
	\begin{example}
		Let $d=1$.	$\Psi(F):=F(\mathrm{id})+F(-\mathrm{id})$, where $\mathrm{id}(x):=x$.
		Define
		$$
		f(x):=\int_0^x\sqrt{\log(1+r^{-2})}\,dr,\qquad
		A(t):=\overline{\sigma}^{2}(T-t)+\frac{1}{2}(\overline{\sigma}^{2}-\underline{\sigma}^{2})(T^2-t^2).
		$$
		Consider the distribution dependent $G$-BSDE \eqref{Eq.3.1} with $\xi=B_T^2$, $h=0$, and
		$$
		g(t,\omega,y,z,F)
		:=f\bigl(y-B_t^2-A(t)\bigr)+z-2B_t(\omega)+\Psi(F).
		$$
		
		Let $\rho(0)=0$ and $\rho(u):=u\log(1+u^{-1})+u$ for $u>0$.
		Then $\rho$ is continuous, non-decreasing and concave, and
		$\int_{0+}du/\rho(u)=+\infty$ since
		$\rho(u)\sim u\log(1/u)$ as $u\downarrow0$.
		For $\delta=|x-y|>0$, since the integrand is even and non-increasing in $|r|$, the integral over an interval of length $\delta$ is maximized by the symmetric placement $[-\delta/2,\delta/2]$; together with the Cauchy--Schwarz inequality, this gives
		$$
		|f(x)-f(y)|^2
		\le 2\delta\int_0^{\delta/2}\log(1+r^{-2})\,dr
		=\delta^2\log(1+4\delta^{-2})+4\delta\arctan\tfrac{\delta}{2}
		\le 4\rho(|x-y|^2).
		$$
		Moreover, $|\Psi(F^1)-\Psi(F^2)|\le 2d(F^1,F^2)$, so
		$$
		\begin{aligned}
		|g(t,y_1,z_1,F^1)-g(t,y_2,z_2,F^2)|^2\le 12\rho(|y_1-y_2|^2)+3|z_1-z_2|^2
		+12d(F^1,F^2)^2.
		\end{aligned}
		$$
		Thus $g$ satisfies $\hyperref[H4.1]{\mathbf{(H4.1) }}$. However, for $x>0$,
		$f(x)/x\ge\sqrt{\log(1+x^{-2})}\to+\infty$ as $x\downarrow0$.
		Hence $g$ is not locally Lipschitz in $y$ at
		$y=B_t^2+A(t)$ and does not satisfy $\hyperref[H3.2]{\mathbf{(H3.2) }}$.
		
		The equation admits the explicit solution
		$$
		Y_t=B_t^2+A(t),\qquad Z_t=2B_t,\qquad
		K_t=\langle B\rangle_t-\overline{\sigma}^{2}t.
		$$
		Indeed, $K$ is a non-increasing $G$-martingale, and the upper
		and lower second moments of $B_t$ give
		$\Psi(\mathbb F_t^Y)=(\overline{\sigma}^{2}-\underline{\sigma}^{2}) t$. Thus
		$g(t,\omega,Y_t,Z_t,\mathbb F_t^Y)=(\overline{\sigma}^{2}-\underline{\sigma}^{2}) t$.
		By $G$-It\^{o}'s formula and
		$A'(t)=-\overline{\sigma}^{2}-(\overline{\sigma}^{2}-\underline{\sigma}^{2})t$,
		$$
		dY_t=-(\overline{\sigma}^{2}-\underline{\sigma}^{2})t\,dt+Z_t\,dB_t+dK_t,\qquad Y_T=B_T^2.
		$$
		This verifies \eqref{Eq.3.1}.
	\end{example}
	
	\section{Discussion and Conclusion}
	In this paper, we have investigated a class of distribution dependent backward stochastic differential equations driven by $G$-Brownian motion. We have established the existence and uniqueness of solutions under Lipschitz and integral-Lipschitz conditions (\hyperref[H3.2]{$\mathbf{(H3.2)}$} and \hyperref[H4.1]{$\mathbf{(H4.1)}$}), respectively. Furthermore, a comparison theorem and several a priori estimates have been obtained.
	
	Both the $G$-BSDE \eqref{Eq.2.3} and its distribution-dependent counterpart \eqref{Eq.3.1} admit a unique solution under their respective assumptions. In both equations, a priori estimates are central to the proof of well-posedness, but the construction of solutions differs. For the $G$-BSDE \eqref{Eq.2.3}, Hu et al. \cite{Hu2014a}  constructed solutions for special data via a fully nonlinear parabolic PDE and extended the construction to the general Lipschitz case by Galerkin-type approximation. For equation~\eqref{Eq.3.1}, we invoke their well-posedness theorem after freezing the distribution argument. The additional step is to show that the prescribed distribution functional agrees with that of the resulting solution. We use a fixed-point argument in the Lipschitz case and a Picard-type iteration, whose convergence is established using the backward Bihari inequality, in the integral-Lipschitz case. This extends existence and uniqueness to generators that depend on $\mathbb F^Y$. Under the additional assumption \hyperref[H3.3]{$\mathbf{(H3.3)}$} on this dependence, we also establish a comparison theorem.
	
	
	The present results provide a theoretical foundation for further investigations of distribution dependent $G$-BSDEs. Some interesting directions for future research include the existence of solutions under weaker continuity conditions, the study of distribution dependent $G$-BSDEs whose generators depend on the distributions of both components $(Y,Z)$ of the solution, the study of distribution dependent forward-backward stochastic differential equations driven by $G$-Brownian motion, and the investigation of their connections with nonlinear partial differential equations through the nonlinear Feynman–Kac formula. Moreover, it is of interest to investigate stochastic optimal control problems in sublinear expectation spaces and the applications of distribution dependent $G$-BSDEs to such problems.

	\section*{Acknowledgements} The authors are very grateful to the anonymous reviewers for their careful reading and valuable suggestions. The work was supported by grants from the National Key R\&D Program of China (Grant No. 2024YFA1013501) and the Shandong Province Natural Science Foundation (Grant No. ZR2024ZD35).
	
\end{document}